\documentclass{amsart}
\usepackage{amssymb}
\usepackage{mathtools,nicefrac}
\usepackage{enumitem}
\usepackage{hyperref}
\usepackage{tikz, tikz-cd}

\newtheorem{theorem}{Theorem}[section]
\newtheorem{proposition}[theorem]{Proposition}
\newtheorem{lemma}[theorem]{Lemma}
\newtheorem{corollary}[theorem]{Corollary}
\newtheorem{maintheorem}{Theorem}

\theoremstyle{definition}
\newtheorem{definition}[theorem]{Definition}
\newtheorem{example}[theorem]{Example}
\theoremstyle{remark}
\newtheorem{remark}[theorem]{Remark}

\numberwithin{equation}{section}

\newcommand*{\defeq}{\mathrel{:=}}

\newcommand{\Cat}{\mathcal{C}}
\newcommand{\G}{\mathcal{G}}
\newcommand{\Hgr}{\mathcal{H}}
\newcommand{\X}{\mathcal{X}}
\newcommand{\dX}{\dot{\mathcal{X}}}
\newcommand{\Y}{\mathcal{Y}}
\newcommand{\U}{\mathcal{U}}
\newcommand{\V}{\mathcal{V}}
\newcommand{\Rel}{\mathcal{R}}
\newcommand{\Rb}{\mathbf{R}}
\newcommand{\IS}{\mathfrak{I}}
\newcommand{\PH}{\mathrm{I}}
\newcommand{\Sl}{\mathcal{S}}
\newcommand{\Pot}{\mathcal{P}}
\newcommand{\N}{\mathbb{N}}
\newcommand{\Cont}{\mathrm{C}}

\newcommand{\Cst}{\mathrm{C}^*}
\DeclareMathOperator{\dom}{dom}
\DeclareMathOperator{\img}{im}
\DeclareMathOperator{\Act}{Act}
\DeclareMathOperator{\PreAct}{PreAct}

\newcommand{\congto}{\xrightarrow{\cong}}
\newcommand{\bbr}[1]{\langle #1\rangle}

\newcommand*{\alb}{\hspace{0pt}} 
\newcommand*{\nb}{\nobreakdash}

\usepackage[lite]{amsrefs}

\renewcommand*{\PrintDOI}[1]{\href{http://dx.doi.org/\detokenize{#1}}{doi: \detokenize{#1}}}

\BibSpec{thesis}{%
  +{}  {\PrintAuthors}                {author}
  +{,} { \textit}                     {title}
  +{:} { \textit}                     {subtitle}
  +{,} { \PrintThesisType}            {type}
  +{,} { }                            {organization}
  +{,} { }                            {address}
  +{,} { \PrintDateB}                 {date}
  +{,} { \eprint}                     {eprint}
  +{,} { }                            {status}
  +{}  { \parenthesize}               {language}
  +{}  { \PrintTranslation}           {translation}
  +{;} { \PrintReprint}               {reprint}
  +{.} { }                            {note}
  +{.} {}                             {transition}
  +{} { \PrintDOI}                   {doi}
  +{}  {\SentenceSpace \PrintReviews} {review}
}

\begin{document}

\title[Locally compact groupoid models]{Locally compact groupoid models for diagrams of groupoid correspondences}

\author{Ralf Meyer}
\address{Mathematisches Institut\\
  Universit\"at G\"ottingen\\
  Bunsenstra\ss e 3--5\\
  37073 G\"ot\-tin\-gen\\
  Germany}
\email{rmeyer2@uni-goettingen.de}

\author{Sazid Akhter Turzo}
\address{Mathematisches Institut\\
  Universit\"at G\"ottingen\\
  Bunsenstra\ss e 3--5\\
  37073 G\"ot\-tin\-gen\\
  Germany}
\email{sazid.turzo@stud.uni-goettingen.de}


\thanks{This work is partially funded by the Deutsche
  Forschungsgemeinschaft (DFG, German Research Foundation) – Project
  number 529300231, and it is part of the project Graph Algebras
  partially supported by EU grant HORIZON-MSCA-SE-2021 Project
  101086394.}

\begin{abstract}
  We study a variant of the groupoid model of a diagram of groupoid
  correspondences, in which the action maps need no longer be
  surjective, but must satisfy a closedness condition.
  For a single groupoid correspondence, this gives the groupoid model
  of its Toeplitz \(\Cst\)\nb-algebra.
  We prove that this groupoid model exists and has a locally compact
  Hausdorff object space for every diagram of locally compact groupoid
  correspondences.
  Covering conditions, which lead to relative Cuntz--Pimsner algebras,
  and a groupoid analogue of Nica covariance give restrictions of this
  groupoid model to invariant subsets of its object space.
  We give sufficient conditions for these subsets to be closed, so
  that the restricted groupoid models are locally compact as well.
\end{abstract}

\maketitle

\section{Introduction}
\label{sec:intro}

Graph \(\Cst\)\nb-algebras are an important class of
\(\Cst\)\nb-algebras, which have by now been generalised in several
directions, allowing topological, higher-rank, and self-similar
graphs.
All these \(\Cst\)\nb-algebras may be described, on the one hand, as
the Cuntz--Pimsner algebras of a \(\Cst\)\nb-correspondence or a
product system and, on the other hand, as a groupoid
\(\Cst\)\nb-algebra of a groupoid associated to the initial data.
Several articles have shown that the bicategory of groupoid
correspondences is an ideal framework for studying these constructions
(see \cites{Albandik-Meyer:Product, Albandik-Meyer:Colimits,
  Albandik:Thesis, Antunes-Ko-Meyer:Groupoid_correspondences,
  Meyer:Diagrams_models, Meyer:Groupoid_models_relative,
  Castro-Meyer:Graph_actors}).
This article advances this theory by providing a variant of the
definition of the groupoid model of a diagram and proving that such a
groupoid model exists and is locally compact for arbitrary diagrams of
locally compact groupoid correspondences.
In addition, we study certain restrictions of this groupoid model to
invariant subsets, which are linked to Cuntz--Pimsner covariance and
Nica-covariance conditions in the realm of \(\Cst\)\nb-algebras.
We give some sufficient conditions for these subsets to be closed,
which ensure that the resulting restricted groupoid models are
locally compact.

Before we explain our results, let us recall a bit more about the
history.
The groupoid correspondence bicategory is an \'etale-groupoid analogue
of the \(\Cst\)\nb-\alb{}correspondence bicategory.
When we restrict the objects to be locally compact Hausdorff spaces
instead of \'etale groupoids, we get the topological correspondences
of Katsura (starting with~\cite{Katsura:class_I}).
Diagrams of such correspondences are related to higher-rank,
topological graph \(\Cst\)\nb-algebras
in~\cite{Albandik-Meyer:Product}.
A diagram of \(\Cst\)\nb-correspondences over a monoid~\(P\) is the
same as a product system over~\(P\) and, if the product system is
proper, then the absolute Cuntz--Pimsner algebra of the product system
is a limit in the bicategory of \(\Cst\)\nb-correspondences
(see~\cite{Albandik-Meyer:Colimits}, where conventions are opposite to
ours, so that limits become colimits).
The construction of groupoid \(\Cst\)\nb-algebras for \'etale
groupoids extends to a homomorphism between the bicategories of
groupoid and \(\Cst\)\nb-correspondences; this maps a diagram of
groupoid correspondences over a monoid~\(P\) to a product system
over~\(P\) (see \cites{Albandik:Thesis,
  Antunes-Ko-Meyer:Groupoid_correspondences}).
If the original diagram is proper, so is the induced product system,
and so the Cuntz--Pimsner algebra is a limit in the
\(\Cst\)\nb-correspondence bicategory.
Assume also that the shape monoid~\(P\) of the diagram of groupoid
correspondences satisfies the Ore conditions (see
\cites{Albandik:Thesis, Meyer:Diagrams_models}).
Then this Cuntz--Pimsner algebra is shown in~\cite{Albandik:Thesis} to
be the \(\Cst\)\nb-algebra of an \'etale groupoid, called the groupoid
model of the diagram of groupoid correspondences.
The definition of the groupoid model is extended
in~\cite{Meyer:Diagrams_models} to arbitrary diagrams.
Examples show, however, that the Cuntz--Pimsner algebra of the product
system and the \(\Cst\)\nb-algebra of the groupoid model need not be
isomorphic in general: the Ore conditions or other extra conditions
are needed for a canonical map between them to be an isomorphism.
The definition of the groupoid model in~\cite{Meyer:Diagrams_models}
is through a universal property.
It is shown in~\cite{Ko-Meyer:Groupoid_models} that such a groupoid
model always exists and that its object space is locally compact and
Hausdorff if the diagram is proper.

The results so far only provide groupoid models and bicategorical
interpretations for absolute Cuntz--Pimsner algebras of proper product
systems, that is, product systems in which the left action on each
correspondence is by compact operators, and Cuntz--Pimsner covariance
is imposed on the entire \(\Cst\)\nb-algebra.
For a single \(\Cst\)\nb-correspondence, a bicategorical
interpretation is provided
in~\cite{Meyer-Sehnem:Bicategorical_Pimsner}.
In particular, this clarifies the functoriality of Cuntz--Pimsner
algebras and Toeplitz algebras of single \(\Cst\)\nb-correspondences.
The groupoid model for a single correspondence is generalised in
\cites{Antunes:Thesis, Meyer:Groupoid_models_relative} to groupoid
correspondences that are only relatively proper on some open invariant
subset of the unit space of the underlying groupoid.
It is shown that the \(\Cst\)\nb-algebra of this groupoid model is
isomorphic to the appropriate relative Cuntz--Pimsner algebra of the
resulting \(\Cst\)\nb-\alb{}correspondence.
As in~\cite{Meyer:Diagrams_models}, the groupoid model is defined by a
universal property that specifies its actions on topological spaces.
This universal property is used in~\cite{Castro-Meyer:Graph_actors} to
construct morphisms from the boundary path groupoid of a graph to
other \'etale groupoids, which then induce \(^*\)\nb-homomorphisms
between the groupoid \(\Cst\)\nb-algebras.

This article changes the definition of an action of a diagram of
groupoid correspondences in~\cite{Meyer:Diagrams_models}: we no longer
require the action maps to be surjective, but we impose a closedness
condition that was discovered in~\cite{Meyer:Groupoid_models_relative}
for a single correspondence.
We prove that the resulting variant of the groupoid model exists and
has a locally compact Hausdorff object space for any diagram of
locally compact groupoid correspondences.
So the theory now works without assuming the diagrams to be proper.
The new actions are more general than in~\cite{Meyer:Diagrams_models}
and so provide a different groupoid model.
The closedness condition turns out to be crucial for the new groupoid
model to be locally compact.

For a single groupoid correspondence, the \(\Cst\)\nb-algebra of the
new groupoid model is the Toeplitz \(\Cst\)\nb-algebra of the
resulting \(\Cst\)\nb-correspondence by
Proposition~\ref{pro:single_correspondence_relative}
and~\cite{Meyer:Groupoid_models_relative}.
The relative Cuntz--Pimsner algebra for an ideal of the form
\(\Cst(\G|_\Rel)\) for an open invariant subset \(\Rel\subseteq \G^0\)
is shown in~\cite{Meyer:Groupoid_models_relative} to be the groupoid
\(\Cst\)\nb-algebra of a relative groupoid model as well; here the
open subset~\(\Rel\) is used to impose an extra covering condition on
actions.
In this article, we also study such covering conditions, specified by
open invariant subsets for all groupoid correspondences in the
diagram.
If these subsets are~\(\G^0_x\) for all correspondences in the
diagram, then we get back the definition of an action
in~\cite{Meyer:Diagrams_models}.
We prove that the groupoid model for actions satisfying the
covering conditions is the restriction of the new groupoid model to a
certain invariant subset of the object space.
This restriction always has a Hausdorff object space, but it is only
locally compact if the relevant subset is locally closed, which need
not happen in general.
If, however, the groupoid correspondences are relatively proper on the
specified subsets as in~\cite{Meyer:Groupoid_models_relative}, then
the relevant subset is closed, hence locally compact.

Besides the covering conditions going back to \cites{Antunes:Thesis,
  Meyer:Groupoid_models_relative}, we also introduce a groupoid
analogue of Nica covariance for product systems.
Once again, the groupoid model for Nica-covariant actions exists
and is the restriction of the new groupoid model to an invariant
subset.
We prove that this subset is closed under an extra assumption that is
inspired by compact alignment for product systems.
Under this assumption, we thus obtain a locally compact \'etale
groupoid that is universal for Nica-covariant actions.

The next question is, obviously, how the groupoid \(\Cst\)\nb-algebra
of this groupoid model for Nica-covariant actions is related to the
Nica--Toeplitz algebra.
We leave this question to a future study, as well as more explicit
computations of the Nica-covariant groupoid model.
As in \cites{Albandik:Thesis, Meyer:Diagrams_models}, an isomorphism
cannot be expected for general diagram shapes.
It is unclear whether the Ore conditions imposed there suffice.

If any two arrows in the shape category with the same target have a
common right multiple, as in the Ore conditions, then actions in the
old sense of~\cite{Meyer:Diagrams_models} are automatically
Nica-covariant.
So in this case the groupoid model in~\cite{Meyer:Diagrams_models} is
also universal for Nica-covariant actions with surjective action maps.

We now explain the main ideas in more detail.
A diagram of groupoid correspondences is a homomorphism~\(F\) from a
small category~\(\Cat\) to the bicategory of groupoid correspondences,
and a \emph{groupoid model} of~\(F\) is an \'etale groupoid whose
actions on spaces correspond naturally to \(F\)\nb-actions.
It is shown in~\cite{Ko-Meyer:Groupoid_models} that a groupoid model
always exists: it is the transformation groupoid of a canonical
inverse semigroup action on the universal \(F\)\nb-action.
In \cites{Meyer:Diagrams_models, Ko-Meyer:Groupoid_models}, the action
maps \(\X_g\times_{\G_y^0} Y_y\to Y_x\) are required to be surjective,
which corresponds to absolute Cuntz--Pimsner covariance.
We drop surjectivity and require instead the closedness condition
of~\cite{Meyer:Groupoid_models_relative}: \(K\cdot Y_y\) must be
closed in~\(Y_x\) for every compact subset \(K\subseteq \X_g/\G_y\).

The key idea is a reformulation of this condition.
For an arrow \(g\colon x\leftarrow y\), let \(Z_g\) be the fibrewise
one-point compactification of the map
\(r_{g*}\colon \X_g/\G_y\to\G_x^0\).
It is obtained by adding a point~\(\infty_u\) over each
\(u\in\G_x^0\).
Given the data of an action on~\(Y\) we define a canonical map
\(\rho_{Y,g}\colon Y_x\to Z_g\) by sending \(\xi\cdot w\) to the
orbit~\([\xi]\) and a point~\(v\) outside the image of the action map
to~\(\infty_{r_Y(v)}\).
The closedness condition says exactly that~\(\rho_{Y,g}\) is
continuous.
Since morphisms intertwine these canonical maps, quotients of actions
by compatible equivalence relations are again actions.
This allows us to follow the existence proof
of~\cite{Ko-Meyer:Groupoid_models}.
Since~\(Z_g\) is always Hausdorff and proper over~\(\G_x^0\), every
action extends to its Stone--\v{C}ech compactification over
\(\G_F^0\defeq\bigsqcup_x \G_x^0\).
This implies the following:

\begin{maintheorem}
  \label{thm:A}
  Every diagram of locally compact groupoid correspondences~\(F\) has
  a universal action~\(\Omega\).
  It is locally compact Hausdorff, and its anchor map
  \(\Omega\to\G_F^0\) is proper.
  The transformation groupoid \(\Omega\rtimes\IS(F)\) for a canonical
  action of an inverse semigroup~\(\IS(F)\) on~\(\Omega\) is a
  groupoid model of~\(F\); it is an \'etale groupoid with locally
  compact Hausdorff object space.
\end{maintheorem}

We also show that the closedness condition and the image conditions
for morphisms need only be checked on a set of arrows that
generates~\(\Cat\) (Section~\ref{sec:generators}).

Covering conditions and Nica covariance are conditions on the
individual points of an action that are preserved and reflected by
morphisms.
For any such condition, the universal action satisfying it is the
largest invariant subset of~\(\Omega\) on which the condition holds,
with the subspace topology, and its groupoid model is the restriction
of \(\Omega\rtimes\IS(F)\) to this invariant subset
(Section~\ref{sec:invariant}).
This subset is closed if the set of points of~\(\Omega\) satisfying
the condition is closed, and then the restricted groupoid model
inherits local compactness from \(\Omega\rtimes\IS(F)\).

A \emph{covariance family} \(\Rb=(\Rel_g)_g\) consists of an open
invariant subset \(\Rel_g\subseteq \G_x^0\) for each arrow
\(g\colon x\leftarrow y\) in~\(\Cat\), with no compatibility
conditions between the subsets~\(\Rel_g\).
An action~\(Y\) \emph{covers}~\(\Rb\) if the image of the action
map \(\X_g\times_{\G_y^0} Y_y\to Y_x\) contains \(r_Y^{-1}(\Rel_g)\)
for each arrow~\(g\).
Equivalently, \(\rho_{Y,g}\) takes values in
\(Z_{g,\Rb}\defeq Z_g\setminus\{\infty_u: u\in\Rel_g\}\).
If \(\Rel_g=\G_x^0\) for all~\(g\), then actions covering~\(\Rb\)
are the actions of \cites{Meyer:Diagrams_models,
  Ko-Meyer:Groupoid_models}.
For a single correspondence, actions covering~\(\Rb\) are the actions
of~\cite{Meyer:Groupoid_models_relative}
(Proposition~\ref{pro:single_correspondence_relative}).
We call~\(F\) \emph{relatively proper} with respect to~\(\Rb\) if the
restriction of~\(r_{g*}\) to the preimage of~\(\Rel_g\) is proper for
every arrow~\(g\).
This is exactly what makes \(Z_{g,\Rb}\) closed in~\(Z_g\).

\begin{maintheorem}
  \label{thm:B}
  Given a covariance family~\(\Rb\), let \(\Omega_\Rb\subseteq\Omega\)
  be the largest invariant subset of the universal
  \(F\)\nb-action~\(\Omega\) on which all canonical
  maps~\(\rho_{\Omega,g}\) take values in~\(Z_{g,\Rb}\), with the
  subspace topology and the restricted action.
  This is a universal action covering~\(\Rb\).
  If~\(F\) is relatively proper with respect to~\(\Rb\), then
  \(\Omega_\Rb\) is closed in~\(\Omega\), so it is locally compact
  Hausdorff and its anchor map is proper.
\end{maintheorem}

An action is \emph{Nica covariant} if, at each point, the set of
arrows whose action image contains that point is directed.
If the diagram shape is the positive cone in a quasi-lattice ordered
group, this is the topological counterpart of Fowler's Nica covariance
for product systems~\cite{Fowler:Product_systems}.

\begin{maintheorem}
  \label{thm:C}
  The largest invariant subset \(\Omega_{\mathrm{N}}\subseteq\Omega\)
  of the universal \(F\)\nb-action~\(\Omega\) on which the action is
  Nica covariant is a universal Nica-covariant action.
  If~\(\Cat\) is left cancellative and right LCM and~\(F\) is
  compactly aligned, then \(\Omega_{\mathrm{N}}\) is closed
  in~\(\Omega\), so it is locally compact Hausdorff and its anchor map
  is proper.
  The same holds for the universal Nica-covariant action covering a
  covariance family~\(\Rb\) if, in addition, \(F\) is relatively
  proper with respect to~\(\Rb\).
\end{maintheorem}

The compact alignment condition for our diagrams is a groupoid
analogue of Fowler's compact alignment condition for product systems.
Theorem~\ref{thm:A} combines Theorems \ref{the:universal_existence},
\ref{the:groupoid_model} and~\ref{the:universal_proper}.
Theorem~\ref{thm:B} is Theorem~\ref{the:covering_universal}.
Theorem~\ref{thm:C} combines Theorems \ref{the:Nica_universal}
and~\ref{the:Nica_universal_proper}.

\subsection*{Acknowledgements}

This article is based on the master's thesis of the second author,
written at the University of G\"ottingen under the supervision of the
first author.
We thank Boris Bilich for helpful discussions and for suggesting some
of the ideas pursued in that thesis.

\subsection*{AI declaration}

An AI model was used to shorten the master's thesis significantly,
based on suggestions by the first author about which parts to keep and
where proofs could be shortened by following a different route.
In addition, the AI model provided much of
Remark~\ref{rem:Nica_motivation} about the link to Nica covariance for
product systems.
An AI model was also used to restructure the article, so that covering
conditions and Nica covariance are treated through restrictions of the
universal action to invariant subsets, following a plan by the
first author.
The text was subsequently carefully checked and changed in several
places.
The authors take responsibility for the correctness of the material.

\section{Preliminaries}
\label{sec:prelim}

\subsection{Groupoid correspondences and diagrams}
\label{sec:diagrams}

We use the conventions of
\cites{Antunes-Ko-Meyer:Groupoid_correspondences,
  Meyer:Diagrams_models,Ko-Meyer:Groupoid_models}.
An \'etale groupoid~\(\G\) is \emph{locally compact} if its object
space~\(\G^0\) is locally compact Hausdorff.
Let \(\Hgr\) and~\(\G\) be locally compact \'etale groupoids.
A locally compact \emph{groupoid correspondence}
\(\X\colon \Hgr\leftarrow\G\) is a space with a left
\(\Hgr\)\nb-action and a right \(\G\)\nb-action that commute, such
that the anchor map \(s\colon \X\to\G^0\) is a local homeomorphism and
the right \(\G\)\nb-action is free and proper (see
\cite{Antunes-Ko-Meyer:Groupoid_correspondences}*{Definition~3.1}).
Then the orbit-space projection \(\pi\colon \X\to\X/\G\) is a local
homeomorphism and \(\X/\G\) is locally compact Hausdorff,
whereas~\(\X\) need not be so.
The anchor map \(r\colon \X\to\Hgr^0\) induces a continuous map
\(r_*\colon \X/\G\to\Hgr^0\).
The correspondence is called \emph{proper} if~\(r_*\) is proper.
Composition of correspondences uses the balanced product
\(\X\circ_\G\Y\defeq (\X\times_{s,\G^0,r}\Y)/\G\), which is again a
locally compact groupoid
correspondence~\cite{Antunes-Ko-Meyer:Groupoid_correspondences}.

A \emph{diagram}~\(F\) of (locally compact) groupoid correspondences
of shape~\(\Cat\) consists of (locally compact) \'etale
groupoids~\(\G_x\) for all objects~\(x\) of~\(\Cat\), (locally
compact) groupoid correspondences \(\X_g\colon\G_x\leftarrow\G_y\) for
all arrows \(g\colon x\leftarrow y\), and isomorphisms
\(\mu_{g,h}\colon \X_g\circ_{\G_y}\X_h\congto\X_{gh}\) for composable
arrows, subject to the usual coherence conditions
(see~\cite{Meyer:Diagrams_models}).
As in~\cite{Meyer:Diagrams_models}, we assume that~\(F\) is normalised
at units, that is, \(\X_{1_x}=\G_x\) and \(\mu_{1_x,g}\)
and~\(\mu_{g,1_y}\) are the canonical maps for all arrows
\(g\colon x\leftarrow y\) in~\(\Cat\).
For composable \(\xi\in\X_g\) and \(\eta\in\X_h\), we write
\(\xi\eta\defeq\mu_{g,h}([\xi,\eta])\).
The diagram is called \emph{proper} if all its groupoid
correspondences are proper.

For an arrow \(g\colon x\leftarrow y\), we write
\(\dX_g\defeq \X_g/\G_y\) and let \(\pi_g\colon \X_g\to \dX_g\) be the
quotient map.
There is an induced continuous map
\[
  r_{g*}\colon \dX_g\to\G_x^0,\quad r_{g*}([\xi])=r(\xi).
\]
For an identity arrow, \(r\) induces a homeomorphism
\(\dX_{1_x}\cong\G_x^0\), and \(r_{1_x*}\) becomes the identity map.
We let \(\G_F^0\defeq\bigsqcup_{x\in\Cat^0}\G_x^0\).

\emph{As a standing assumption, we tacitly assume all our groupoid
  correspondences to be locally compact.}
Most \'etale groupoids that we meet will also be locally compact, but
there are some exceptions such as \(\Omega_\Rb \rtimes\IS(F)\), where
the object space is only locally compact under extra conditions.

\subsection{Slices and the inverse semigroup of a diagram}
\label{sec:slices}

A \emph{slice} of a correspondence \(\X_g\colon\G_x\leftarrow\G_y\) is
an open subset \(\U\subseteq\X_g\) on which both \(s\) and~\(\pi_g\)
are injective.
For \(\X_{1_x}=\G_x\), these are the bisections of~\(\G_x\).
Slices form a basis of the topology,
see~\cite{Antunes-Ko-Meyer:Groupoid_correspondences}.
The restrictions of \(s\) and~\(\pi_g\) to a slice~\(\U\) are
homeomorphisms onto the open subsets \(s(\U)\subseteq\G^0_y\) and
\(\pi_g(\U)\subseteq \dX_g\).
We define homeomorphisms and continuous maps
\[
  \U_*\defeq \pi_g\circ (s|_\U)^{-1}\colon s(\U)\congto \pi_g(\U),\qquad
  \U^\dagger\defeq r\circ(s|_\U)^{-1} = r_{g*}\circ\U_*\colon s(\U)\to\G_x^0.
\]
Let \(\U\subseteq\X_g\) and \(\V\subseteq\X_h\) be slices.
If \(g\) and~\(h\) are composable, then
\[
  \U\V\defeq\{\xi\eta: \xi\in\U,\ \eta\in\V,\ s(\xi)=r(\eta)\}
\]
is a slice of~\(\X_{gh}\); otherwise, let \(\U\V\defeq\emptyset\).
If \(h=g\), then
\[
  \bbr{\U\mid\V}\defeq \{\bbr{\xi\mid\eta}: \xi\in\U,\ \eta\in\V,\
  \pi_g(\xi)=\pi_g(\eta)\}
\]
is a bisection of~\(\G_y\), where \(\bbr{\xi\mid\eta}\in\G_y\) is the
unique arrow with \(\xi\cdot\bbr{\xi\mid\eta}=\eta\); see
\cites{Antunes-Ko-Meyer:Groupoid_correspondences,
  Meyer:Diagrams_models}.
Elementary computations give
\begin{equation}
  \label{eq:source_products}
  s(\U\V)=\{u\in s(\V): \V^\dagger(u)\in s(\U)\},\quad
  s(\bbr{\U\mid\V}) = \{u\in s(\V): \V_*(u)\in\pi_g(\U)\}.
\end{equation}
Let \(\Sl(F)\) be the semigroup of slices of all
correspondences~\(\X_g\), where we identify the empty slices of
all~\(\X_g\) and define \(\U\V=\emptyset\) if \(\U,\V\) are not
composable.

\begin{definition}[\cite{Meyer:Diagrams_models}*{Definition~5.7}]
  \label{def:IS}
  Let \(\IS(F)\) be the inverse semigroup generated by symbols
  \(\Theta(\U)\) for \(\U\in\Sl(F)\), subject to the relations
  \(\Theta(\U\V)=\Theta(\U)\Theta(\V)\) for all \(\U,\V\in\Sl(F)\) and
  \(\Theta(\U)^*\Theta(\V)=\Theta(\bbr{\U\mid\V})\) for slices
  \(\U,\V\) of the same correspondence.
\end{definition}

For a topological space~\(Y\), let \(\PH(Y)\) be the inverse semigroup
of homeomorphisms between open subsets of~\(Y\).
An \emph{action} of an inverse semigroup~\(S\) on~\(Y\) is a
homomorphism \(\vartheta\colon S\to\PH(Y)\).
A continuous map \(f\colon Y\to Y'\) between \(S\)\nb-spaces is
\emph{\(S\)\nb-equivariant} if
\(f\circ\vartheta(t)=\vartheta'(t)\circ f\) as partial maps for all
\(t\in S\).
In particular, this requires
\begin{equation}
  \label{eq:domain_preimage}
  f^{-1}(\dom\vartheta'(t))=\dom\vartheta(t)
\end{equation}
for all \(t\in S\) because two partial maps are only equal when they
have the same domain.
If~\(S\) is generated by a subset~\(T\), then it suffices to check
\(f\circ\vartheta(t)=\vartheta'(t)\circ f\) for \(t\) and~\(t^*\) with
\(t\in T\).

\subsection{Stone--\v{C}ech compactifications over a base}
\label{sec:Stone-Cech}

Let~\(B\) be a locally compact Hausdorff space.
A \emph{\(B\)-space} is a topological space~\(Y\) with a continuous
map \(r_Y\colon Y\to B\).
A continuous map is \emph{proper} if preimages of compact subsets are
compact.
A \(B\)\nb-space is \emph{Hausdorff and proper} if~\(Y\) is Hausdorff
and~\(r_Y\) is proper.
Such a space is locally compact: if \(L\) is a compact neighbourhood
of \(r_Y(v)\), then \(r_Y^{-1}(L)\) is a compact neighbourhood
of~\(v\).
A closed subspace of a Hausdorff and proper \(B\)\nb-space is again
Hausdorff and proper.
The \emph{Stone--\v{C}ech compactification of~\(Y\) over~\(B\)},
denoted \(\beta_B Y\), is the spectrum of the closed ideal in
\(\Cont_b(Y)\) generated by \(r_Y^*(\Cont_0(B))\).
It is called the relative Stone--\v{C}ech compactification
in~\cite{Ko-Meyer:Groupoid_models}.
We use the following facts from
\cite{Ko-Meyer:Groupoid_models}*{Section~4}.

\begin{proposition}
  \label{pro:Stone-Cech}
  Let \(Y\) be a \(B\)-space.
  \begin{enumerate}[label=\textup{(\ref*{pro:Stone-Cech}.\arabic*)},
    leftmargin=*,labelindent=0em]
  \item \label{pro:Stone-Cech_proper}%
    \(\beta_B Y\) is a Hausdorff and proper \(B\)\nb-space, and there
    is a continuous \(B\)-map \(\iota_Y\colon Y\to\beta_B Y\) with
    dense image.
  \item \label{pro:Stone-Cech_extend}%
    Every continuous \(B\)-map from~\(Y\) to a Hausdorff and proper
    \(B\)-space~\(P\) extends uniquely to a continuous \(B\)-map
    \(\beta_B Y\to P\).
  \item \label{pro:Stone-Cech_restrict}%
    If \(V\subseteq B\) is open, then \(\iota_Y\) induces a
    homeomorphism of \(V\)-spaces
    \[
      \beta_V(r_Y^{-1}(V))\cong r_{\beta_B Y}^{-1}(V).
    \]
  \item \label{pro:Stone-Cech_base_change}%
    Let \(q\colon B_1\to B\) be a proper continuous map between
    locally compact Hausdorff spaces and let \(r_1\colon Y\to B_1\) be
    continuous with \(q\circ r_1=r_Y\).
    Then there is a unique homeomorphism
    \(\beta_{B_1} Y\cong\beta_B Y\) compatible with the maps
    from~\(Y\).
    Under it, the anchor map \(\beta_{B_1}Y \to B_1\) becomes the
    unique extension of~\(r_1\) provided
    by~\ref{pro:Stone-Cech_extend}.
  \end{enumerate}
\end{proposition}

\begin{proof}
  See \cite{Ko-Meyer:Groupoid_models}*{Section~4} for
  \ref{pro:Stone-Cech_proper}--\ref{pro:Stone-Cech_restrict}.
  In~\ref{pro:Stone-Cech_base_change}, the homomorphism~\(q^*\) maps
  \(\Cont_0(B)\) to~\(\Cont_0(B_1)\) because~\(q\) is proper, and it
  is nondegenerate as well.
  Hence the ideals in \(\Cont_b(Y)\) generated by
  \(r_1^*\Cont_0(B_1)\) and \(r_Y^*\Cont_0(B)\) coincide.
  The last claim holds because both maps to the Hausdorff
  space~\(B_1\) agree on the dense subset \(\iota_Y(Y)\).
\end{proof}

\begin{lemma}
  \label{lem:extend_homeo}
  Let \(D_1\) be a \(B_1\)-space and let \(D_2\) be a \(B_2\)-space.
  Let \(q\colon B_1\to B_2\) and \(f\colon D_1\to D_2\) be homeomorphisms
  with \(r_{D_2}\circ f=q\circ r_{D_1}\).
  There is a unique homeomorphism
  \(\beta f\colon \beta_{B_1}D_1\to\beta_{B_2}D_2\) with
  \(\beta f\circ\iota_{D_1}=\iota_{D_2}\circ f\), and it satisfies
  \(r_{\beta D_2}\circ\beta f = q\circ r_{\beta D_1}\).
\end{lemma}

\begin{figure}[htbp]
  \centering
  \begin{tikzcd}[row sep=small]
    D_1 \ar[rrr, "f", "\cong"'] \ar[dd, "r_{D_1}"']
    \ar[dr, "\iota_{D_1}"] &&&
    D_2 \ar[dd, "r_{D_2}"]
    \ar[dl, "\iota_{D_2}"']\\
    & \beta_{B_1}D_1 \ar[r, dashed, "\beta f", "\cong"'] \ar[dl, near start, "r_{\beta D_1}"']
    & \beta_{B_2}D_2 \ar[dr, "r_{\beta D_2}", near start] \\
    B_1 \ar[rrr, "q", "\cong"'] &&& B_2
  \end{tikzcd}
  \caption{The data in Lemma~\ref{lem:extend_homeo} provides all the
    solid maps in the figure and makes the whole rectangle and the two
    triangles commute.
    The lemma says that there is a unique dashed homeomorphism making
    the upper quadrilateral commute and that this makes the whole
    diagram commute.}
  \label{fig:extend_homeo}
\end{figure}
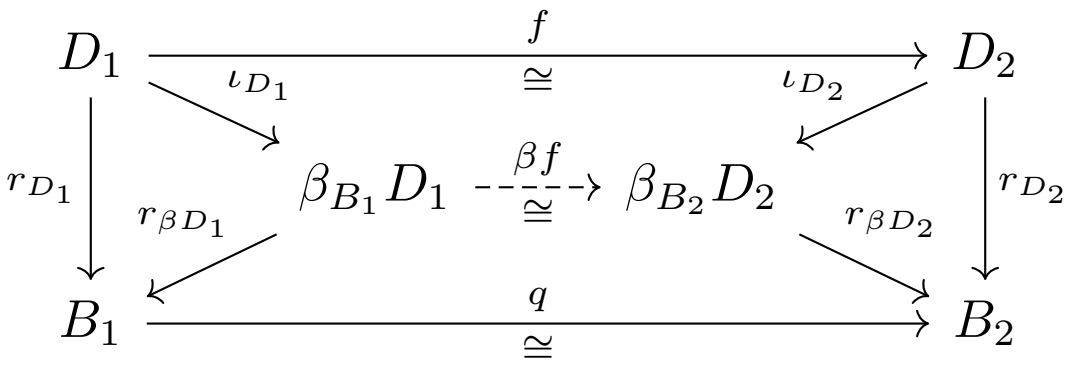

\begin{proof}
  View \(D_2\) and \(\beta_{B_2}D_2\) as \(B_1\)-spaces
  through~\(q^{-1}\).
  Then \(\beta_{B_2}D_2\) is Hausdorff and proper over~\(B_1\), and it
  is \(\beta_{B_1}D_2\) by~\ref{pro:Stone-Cech_base_change}.
  Hence \(\iota_{D_2}\circ f\) extends uniquely to a
  \(B_1\)-map~\(\beta f\), and similarly~\(f^{-1}\) extends.
  Both composites of these extensions restrict to the identity on
  dense subsets.
  By the uniqueness in~\ref{pro:Stone-Cech_extend}, they are identity
  maps.
\end{proof}

\subsection{Fibrewise one-point compactifications}
\label{sec:Z}

Fix an arrow \(g\colon x\leftarrow y\).  Let
\[
  Z_g\defeq \dX_g\sqcup\{\infty_u : u\in\G_x^0\}.
\]
Define \(p_g\colon Z_g\to\G_x^0\) by \(p_g|_{\dX_g}=r_{g*}\) and
\(p_g(\infty_u)=u\).
For \(A\subseteq\G_x^0\), let \(\infty_A\defeq\{\infty_u: u\in A\}\).
For an open subset \(V\subseteq\G_x^0\) and a compact subset
\(K\subseteq \dX_g\), let
\[
  N(V,K)\defeq \infty_V\cup\bigl(r_{g*}^{-1}(V)\setminus K\bigr).
\]
We equip~\(Z_g\) with the topology generated by the open subsets
of~\(\dX_g\) and the sets~\(N(V,K)\).

\begin{proposition}
  \label{pro:Z}
  The sets \(N(V,K)\) and the open subsets of~\(\dX_g\) form a basis
  for the topology of~\(Z_g\).
  With this topology:
  \begin{enumerate}[label=\textup{(\ref*{pro:Z}.\arabic*)},
    leftmargin=*,labelindent=0em]
  \item \label{pro:Z_open}%
    \(\dX_g\) is an open subspace of~\(Z_g\) with its original
    topology;
  \item \label{pro:Z_infty}%
    \(\infty_{\G_x^0}\) is a closed subspace homeomorphic
    to~\(\G_x^0\);
  \item \label{pro:Z_Hausdorff}%
    \(Z_g\) is locally compact Hausdorff and~\(p_g\) is continuous and
    proper;
  \item \label{pro:Z_fibres}%
    If \(u\in\G_x^0\), then \(p_g^{-1}(u)\) is the one-point
    compactification of \(r_{g*}^{-1}(u)\).
  \end{enumerate}
\end{proposition}

\begin{proof}
  We have \(N(V,K)\cap N(V',K')=N(V\cap V',K\cup K')\).
  For \(O\subseteq \dX_g\) open,
  \(N(V,K)\cap O = (r_{g*}^{-1}(V)\setminus K)\cap O\) is open
  in~\(\dX_g\) because compact subsets of~\(\dX_g\) are closed.
  Hence these sets form a basis, and \ref{pro:Z_open}
  and~\ref{pro:Z_infty} follow because \(N(V,K)\cap \dX_g\) is open
  in~\(\dX_g\) and \(N(V,K)\cap\infty_{\G_x^0}=\infty_V\).
  Statement~\ref{pro:Z_fibres} is clear from the definition of the
  topology.
  
  For~\ref{pro:Z_Hausdorff}, we check the Hausdorff property.
  Two points of~\(\dX_g\) are separated in~\(\dX_g\).
  To separate \(\infty_u\) from \(e\in \dX_g\), take a compact
  neighbourhood~\(K\) of~\(e\) and use \(N(\G_x^0,K)\) and the
  interior of~\(K\).
  To separate \(\infty_u\) and~\(\infty_v\) for \(u\neq v\), take
  disjoint open neighbourhoods \(V\ni u\) and \(V'\ni v\); then
  \(N(V,\emptyset)\cap N(V',\emptyset)=\emptyset\).
  The map~\(p_g\) is continuous because
  \(p_g^{-1}(V)=N(V,\emptyset)\).

  To see that~\(p_g\) is proper, let \(L\subseteq\G_x^0\) be compact
  and let \((O_i)\) be an open cover of \(p_g^{-1}(L)\).
  For \(u\in L\), choose \(N(V_u,K_u)\) contained in some~\(O_i\) and
  containing~\(\infty_u\).
  Finitely many~\(V_{u_1},\dotsc,V_{u_n}\) cover~\(L\).
  The remainder \(p_g^{-1}(L)\setminus\bigcup_j N(V_{u_j},K_{u_j})\)
  is closed in~\(Z_g\) and contained in
  \(r_{g*}^{-1}(L)\cap\bigcup_j K_{u_j}\), which is compact.
  So finitely many~\(O_i\) cover~\(p_g^{-1}(L)\).
  It follows that~\(Z_g\) is locally compact because~\(p_g\) is proper
  and a Hausdorff space that is proper over a locally compact space is
  locally compact.
\end{proof}

\begin{remark}
  \label{rem:Gelfand}
  Equivalently, \(\Cont_0(Z_g)\) is the \(\Cst\)-subalgebra
  \[
    \{(a,a\circ r_{g*}+b) : a\in\Cont_0(\G_x^0),
    \ b\in\Cont_0(\dX_g)\} \subseteq
    \Cont_b(\G_x^0)\oplus\Cont_b(\dX_g).
  \]
  This is how~\(Z_g\) is defined in~\cite{Meyer:Groupoid_models_relative}.
\end{remark}

\section{Pre-actions, canonical maps and actions}
\label{sec:actions}

\subsection{Pre-actions}

\begin{definition}
  \label{def:pre-action}
  An \emph{\(F\)\nb-pre-action} on a topological space \(Y\) consists of
  the following data:
  \begin{itemize}
  \item a decomposition \(Y=\bigsqcup_{x\in\Cat^0}Y_x\) into clopen
    subsets;
  \item continuous maps \(r_Y\colon Y_x\to\G_x^0\), which we combine
    to a single map
    \[
      r_Y\colon Y\to\G_F^0 = \bigsqcup_{x\in\Cat^0} \G_x^0;
    \]
  \item for each arrow \(g\colon x\leftarrow y\), a continuous, open
    map
    \[
      \alpha_g\colon \X_g\times_{s,\G_y^0,r_Y}Y_y\to Y_x,\qquad
      (\xi,w)\mapsto\xi\cdot w.
    \]
  \end{itemize}
  This data must satisfy the following conditions:
  \begin{enumerate}[label=\textup{(\ref*{def:pre-action}.\arabic*)},
    leftmargin=*,labelindent=0em]
  \item \label{def:pre-action_groupoid}%
    \(1_u\cdot w = w\) for all \(x\in\Cat^0\),
    \(u\in\G_x^0 \subseteq \X_{1_x}\), \(w\in Y_x\) with
    \(r_Y(w) = u\);
  \item \label{def:pre-action_anchor}%
    \(r_Y(\xi\cdot w)=r(\xi)\) for \(\xi\in\X_g\), \(w\in Y_y\) with
    \(s(\xi)= r_Y(w)\);
  \item \label{def:pre-action_assoc}%
    \(\xi\cdot(\eta\cdot w)=(\xi\eta)\cdot w\) for composable
    \(\xi\in\X_g\), \(\eta\in\X_h\) and \(w\in Y\);
  \item \label{def:pre-action_fibres}%
    if \(\xi\cdot w=\xi'\cdot w'\) for \(\xi,\xi'\in\X_g\),
    \(w,w'\in Y_y\) with \(s(\xi) = r_Y(w)\) and
    \(s(\xi') = r_Y(w')\), then there is \(\gamma\in\G_y\) with
    \(\xi'=\xi\gamma\) and \(w=\gamma\cdot w'\).
  \end{enumerate}
  We write \(\X_g\cdot Y_y\defeq \img\alpha_g\).
\end{definition}

Conditions \ref{def:pre-action_groupoid}, \ref{def:pre-action_anchor}
for \(g=1_x\), and~\ref{def:pre-action_assoc} for \(g=h=1_x\) say
that~\(\alpha_{1_x}\) is a left \(\G_x\)\nb-action on~\(Y_x\) with
anchor map~\(r_Y\).
An action of~\(F\) in the sense of \cites{Meyer:Diagrams_models,
  Ko-Meyer:Groupoid_models} is the same as an \(F\)\nb-pre-action with
\(\X_g\cdot Y_y=Y_x\) for all~\(g\).
Note that we do not assume~\(Y\) to be locally compact or Hausdorff.
 
\begin{lemma}
  \label{lem:pre-action_basic}
  Let~\(Y\) be an \(F\)\nb-pre-action and
  \(x \overset{g}\leftarrow y\overset{h}\leftarrow z\) arrows
  in~\(\Cat\).
  Then:
  \begin{enumerate}[label=\textup{(\ref*{lem:pre-action_basic}.\arabic*)},
    leftmargin=*,labelindent=0em]
  \item \label{lem:pre-action_homeo}%
    the subset \(\X_g\cdot Y_y\) is \(\G_x\)\nb-invariant and open
    and~\(\alpha_g\) induces a \(\G_x\)\nb-equivariant homeomorphism
    \(\X_g\circ_{\G_y}Y_y\congto\X_g\cdot Y_y\);
  \item \label{lem:pre-action_compose}%
    \(\X_{gh}\cdot Y_z=\X_g\cdot(\X_h\cdot Y_z)\).
  \end{enumerate}
\end{lemma}

\begin{proof}
  By conditions \ref{def:pre-action_assoc}
  and~\ref{def:pre-action_fibres}, the fibres of~\(\alpha_g\) are the
  orbits of the diagonal \(\G_y\)\nb-action.
  Hence~\(\alpha_g\) induces a continuous, open, injective map
  \(\X_g\circ_{\G_y}Y_y\to Y_x\).
  This map is still \(\G_x\)\nb-equivariant.
  So its image \(\X_g\cdot Y_y\) is \(\G_x\)\nb-invariant and open
  in~\(Y_x\), and~\ref{lem:pre-action_homeo} follows.
  For~\ref{lem:pre-action_compose},
  condition~\ref{def:pre-action_assoc} gives
  \(\X_g\cdot(\X_h\cdot Y_z)\subseteq\X_{gh}\cdot Y_z\).
  Conversely, every element of~\(\X_{gh}\) has the form~\(\xi\eta\)
  because \(\mu_{g,h}\) is surjective.
  Then \((\xi\eta)\cdot w=\xi\cdot(\eta\cdot w)\).
\end{proof}

The following lemma is an analogue of
\cite{Meyer:Diagrams_models}*{Lemma~5.3}.

\begin{lemma}[Slice description]
  \label{lem:slice_description}
  Let~\(Y\) be a space and \(r_Y\colon Y\to\G_F^0\) a continuous map.
  Let \(Y_x \subseteq Y\) be the preimage of
  \(\G^0_x\subseteq \G_F^0\), so that
  \(Y = \bigsqcup_{x\in\Cat^0} Y_x\).
  There is a bijection between \(F\)\nb-pre-actions on~\(Y\) with
  anchor map~\(r_Y\) and families of partial homeomorphisms
  \((\vartheta(\U))_{\U\in\Sl(F)}\) of~\(Y\) satisfying the following
  conditions for all slices \(\U\subseteq\X_g\), \(\V\subseteq\X_h\)
  with \(g\colon x\leftarrow y\) in~\(\Cat\):
  \begin{enumerate}[label=\textup{(\ref*{lem:slice_description}.\arabic*)},
    leftmargin=*,labelindent=0em]
  \item \label{lem:slice_S1}%
    \(\dom\vartheta(\U)=r_Y^{-1}(s(\U))\) and
    \(r_Y\circ\vartheta(\U)=\U^\dagger\circ r_Y\);
  \item \label{lem:slice_S2}%
    \(\vartheta(\U\V)=\vartheta(\U)\vartheta(\V)\);
  \item \label{lem:slice_S3}%
    if \(h=g\), then
    \(\vartheta(\U)^*\vartheta(\V)=\vartheta(\bbr{\U\mid\V})\);
  \item \label{lem:slice_S4}%
    if \(W\subseteq\G_x^0\) is open and viewed as a slice
    of~\(\X_{1_x}\), then \(\vartheta(W)\) is the identity map on
    \(r_Y^{-1}(W)\).
  \end{enumerate}
  The bijection is determined by \(\vartheta(\U)(w)=\xi\cdot w\),
  where \(\xi\in\U\) is the unique element with \(s(\xi)=r_Y(w)\).
  Any such family extends uniquely to an action of \(\IS(F)\)
  on~\(Y\).
\end{lemma}

\begin{proof}
  Let~\(Y\) be an \(F\)\nb-pre-action.
  For a slice \(\U\subseteq\X_g\), \(\vartheta(\U)\) is the
  restriction of~\(\alpha_g\) to the open subset
  \(\U\times_{s,r}Y_y\cong r_Y^{-1}(s(\U))\).
  Hence \(\vartheta(\U)\) is continuous and open.
  It is injective: if \(\xi\cdot w=\xi'\cdot w'\) with
  \(\xi,\xi'\in\U\), then \(\xi'=\xi\gamma\) for some
  \(\gamma \in \G_y\) by~\ref{def:pre-action_fibres}, so
  \(\pi_g(\xi)=\pi_g(\xi')\).
  This forces \(\xi=\xi'\) because~\(\U\) is a slice.
  So~\(\gamma\) is a unit and \(w=w'\).
  Hence, \(\vartheta(\U)\) is a partial homeomorphism.

  \ref{lem:slice_S1} follows from
  condition~\ref{def:pre-action_anchor}, \ref{lem:slice_S4} from
  condition~\ref{def:pre-action_groupoid}, and \ref{lem:slice_S2} from
  condition~\ref{def:pre-action_assoc} and because both sides
  of~\ref{lem:slice_S2} are empty if \(g\) and~\(h\) are not
  composable.
  For~\ref{lem:slice_S3}, let
  \(v\in\dom\vartheta(\U)^*\vartheta(\V)\).
  Equivalently, there are
  \(w = \vartheta(\U)^*\vartheta(\V)(v) \in Y_y\) and \(\eta\in\V\),
  \(\xi\in\U\) with \(\eta\cdot v=\xi\cdot w\).
  By~\ref{def:pre-action_fibres}, \(\eta=\xi\gamma\) and
  \(w=\gamma\cdot v\) with
  \(\gamma=\bbr{\xi\mid\eta}\in\bbr{\U\mid\V}\), so
  \(\vartheta(\U)^*\vartheta(\V)(v)=\vartheta(\bbr{\U\mid\V})(v)\).
  Conversely, if \(r_Y(v)\in s(\bbr{\U\mid\V})\), pick
  \(\gamma=\bbr{\xi\mid\eta}\) with source~\(r_Y(v)\).
  Then \(\eta\cdot v=\xi\cdot(\gamma\cdot v)\in\img\vartheta(\U)\).
  So the domains also agree.

  Conversely, let a family as above be given.
  For \(\xi\in\X_g\) and \(w\in Y\) with \(s(\xi)=r_Y(w)\), define
  \(\xi\cdot w\defeq \vartheta(\U)(w)\) for some slice \(\U\ni\xi\).
  This does not depend on~\(\U\).
  Indeed, if \(\xi\in\U\cap\V\) and \(W\defeq s(\U\cap\V)\), then
  \(\U W=\U\cap\V=\V W\) because \(s\) is injective on slices.
  So \ref{lem:slice_S2} and~\ref{lem:slice_S4} give
  \(\vartheta(\U)(w)=\vartheta(\U W)(w)=\vartheta(\V
  W)(w)=\vartheta(\V)(w)\).
  On the open subset \(\U\times_{s,r}Y_y\cong r_Y^{-1}(s(\U))\), the
  map \(\alpha_g\) is~\(\vartheta(\U)\).
  Since slices cover~\(\X_g\), \(\alpha_g\) is continuous and open.

  Conditions \ref{def:pre-action_groupoid},
  \ref{def:pre-action_anchor} and~\ref{def:pre-action_assoc} follow
  from \ref{lem:slice_S1}, \ref{lem:slice_S2} and~\ref{lem:slice_S4},
  using that \(\xi\eta\in\U\V\) has source \(s(\eta)\).
  For~\ref{def:pre-action_fibres}, let \(\xi\cdot w=\xi'\cdot w'\)
  with \(\xi\in\U\), \(\xi'\in\V\).
  Then
  \(w=\vartheta(\U)^*\vartheta(\V)(w')=\vartheta(\bbr{\U\mid\V})(w')=\gamma\cdot
  w'\) for the unique
  \(\gamma=\bbr{\zeta\mid\zeta'}\in\bbr{\U\mid\V}\) with
  \(s(\gamma)=r_Y(w')\).
  Here \(s(\zeta')=s(\gamma)=s(\xi')\) and
  \(s(\zeta)=r(\gamma)=r_Y(w)=s(\xi)\), so \(\zeta=\xi\) and
  \(\zeta'=\xi'\), that is, \(\xi'=\xi\gamma\).

  The two constructions are easily seen to be inverse to each other.
  The last statement follows from the universal property
  of~\(\IS(F)\).
\end{proof}

\subsection{The canonical maps and actions of diagrams}
\label{sec:canonical}

\begin{definition}
  \label{def:canonical_map}
  Let~\(Y\) be an \(F\)\nb-pre-action and \(g\colon x\leftarrow y\).
  The \emph{canonical map} \(\rho_{Y,g}\colon Y_x\to Z_g\) is defined
  by
  \[
    \rho_{Y,g}(v)\defeq
    \begin{cases}
      [\xi]\in \dX_g & \text{if } v=\xi\cdot w\in\X_g\cdot Y_y,\\
      \infty_{r_Y(v)} & \text{if } v\notin\X_g\cdot Y_y.
    \end{cases}
  \]
  For \(A\subseteq \dX_g\), let
  \(A\cdot_g Y_y\defeq\{\xi\cdot w : [\xi]\in
  A\}=\rho_{Y,g}^{-1}(A)\).
\end{definition}

\begin{lemma}
  \label{lem:canonical_basic}
  The map \(\rho_{Y,g}\) is well defined and satisfies
  \(p_g\circ\rho_{Y,g}=r_Y\) and
  \(\rho_{Y,g}^{-1}(\dX_g)=\X_g\cdot Y_y\).
  Its restriction to the open subset \(\X_g\cdot Y_y\) is continuous.
  If \(\U\subseteq\X_g\) is a slice, then
  \(\img\vartheta(\U)=\rho_{Y,g}^{-1}(\pi_g(\U))\) and
  \(\rho_{Y,g}\circ\vartheta(\U)=\U_*\circ r_Y\).
\end{lemma}

\begin{proof}
  Well-definedness follows from condition~\ref{def:pre-action_fibres},
  and \(p_g\circ\rho_{Y,g}=r_Y\) from
  condition~\ref{def:pre-action_anchor}.
  On \(\X_g\cdot Y_y\), \(\rho_{Y,g}\) is the composite of the inverse
  of the homeomorphism in~\ref{lem:pre-action_homeo} and the
  continuous map \([\xi,w]\mapsto[\xi]\), followed by the inclusion of
  the open subset~\(\dX_g\).
  Therefore, the restriction of~\(\rho_{Y,g}\) to \(\X_g\cdot Y_y\) is
  continuous.

  For the last claim,
  \(\rho_{Y,g}(\xi\cdot w)=\pi_g(\xi)=\U_*(r_Y(w))\) for \(\xi\in\U\).
  Conversely, let \(\rho_{Y,g}(v)\in\pi_g(\U)\), say \(v=\xi'\cdot w\)
  with \(\xi'=\xi\gamma\) and \(\xi\in\U\).
  Then \(v=\xi\cdot(\gamma\cdot w)\in\img\vartheta(\U)\).
\end{proof}

The following proposition is closely related to
\cite{Meyer:Groupoid_models_relative}*{Lemma~3.8}.
With the definition of~\(Z_g\)
in~\cite{Meyer:Groupoid_models_relative}, it is not hard to show that
\cite{Meyer:Groupoid_models_relative}*{(3.8.2)} is equivalent to the
continuity of the map \(\rho_{Y,g}\colon Y_x\to Z_g\).
  
\begin{proposition}
  \label{pro:closed_iff_continuous}
  Let~\(Y\) be an \(F\)\nb-pre-action and \(g\colon x\leftarrow y\).
  The map \(\rho_{Y,g}\) is continuous if and only if
  \(K\cdot_g Y_y\) is closed in~\(Y_x\) for every compact subset
  \(K\subseteq \dX_g\).
\end{proposition}

\begin{proof}
  If \(\rho_{Y,g}\) is continuous, then
  \(K\cdot_g Y_y=\rho_{Y,g}^{-1}(K)\) is closed because~\(K\) is
  compact in the Hausdorff space~\(Z_g\).

  Conversely, assume that all~\(K\cdot_g Y_y\) are closed.
  By Lemma~\ref{lem:canonical_basic}, it remains to check continuity
  at \(v\notin\X_g\cdot Y_y\).
  Let \(N(V,K)\) be a basic neighbourhood of
  \(\rho_{Y,g}(v)=\infty_{r_Y(v)}\).
  Then \(O\defeq r_Y^{-1}(V)\setminus K\cdot_g Y_y\) is an open
  neighbourhood of~\(v\), and we claim
  \(\rho_{Y,g}(O)\subseteq N(V,K)\).
  Let \(w\in O\).
  If \(w\notin\X_g\cdot Y_y\), then
  \(\rho_{Y,g}(w)=\infty_{r_Y(w)}\in\infty_V\).
  Otherwise, \(\rho_{Y,g}(w)\in \dX_g\setminus K\) and
  \(r_{g*}(\rho_{Y,g}(w))=r_Y(w)\in V\).
  This proves \(\rho_{Y,g}(O)\subseteq N(V,K)\).
\end{proof}

\begin{definition}
  \label{def:action}
  An \emph{\(F\)\nb-action} is an \(F\)\nb-pre-action~\(Y\) such that,
  for every arrow \(g\colon x\leftarrow y\), the canonical map
  \(\rho_{Y,g}\colon Y_x\to Z_g\) is continuous.
\end{definition}

By Proposition~\ref{pro:closed_iff_continuous}, an
\(F\)\nb-pre-action is an \(F\)\nb-action if and only if it satisfies
the \emph{closedness condition}: \(K\cdot_g Y_y\) is closed in~\(Y_x\)
for all arrows \(g\colon x\leftarrow y\) and all compact subsets
\(K\subseteq \dX_g\).
This is the closedness condition
of~\cite{Meyer:Groupoid_models_relative}*{Definition~3.1}, imposed for
every arrow.

If \(\X_g\cdot Y_y=Y_x\), then \(\rho_{Y,g}\) is continuous by
Lemma~\ref{lem:canonical_basic}.
So the closedness condition for identity arrows is automatic, and the
actions of \cites{Meyer:Diagrams_models, Ko-Meyer:Groupoid_models} are
\(F\)\nb-actions because they have surjective action maps.
In general, the closedness condition is not automatic by
\cite{Meyer:Groupoid_models_relative}*{Example~3.6}.

\section{Morphisms}
\label{sec:morphisms}

\begin{definition}
  \label{def:morphism}
  A \emph{morphism} of \(F\)\nb-pre-actions \(f\colon Y\to Y'\) is a
  continuous map that satisfies the following conditions:
  \begin{enumerate}[label=\textup{(\ref*{def:morphism}.\arabic*)},
    leftmargin=*,labelindent=0em]
  \item \label{def:morphism_1}%
    \(f(Y_x)\subseteq Y'_x\) and \(r_{Y'}\circ f=r_Y\);
  \item \label{def:morphism_2}%
    \(f(\xi\cdot w)=\xi\cdot f(w)\) for all \(g\) and all
    \((\xi,w)\) in the domain of~\(\alpha_g\);
  \item \label{def:morphism_3}%
    the \emph{image condition}
    \(f^{-1}(\X_g\cdot Y'_y)\subseteq\X_g\cdot Y_y\) holds for all
    arrows \(g\colon x\leftarrow y\).
  \end{enumerate}
  This defines a category \(\PreAct(F)\).
  Let \(\Act(F)\) be its full subcategory of \(F\)\nb-actions.
\end{definition}

Since \ref{def:morphism_2} implies
\(f(\X_g\cdot Y_y)\subseteq\X_g\cdot Y'_y\), the image
condition~\ref{def:morphism_3} is equivalent to
\(f^{-1}(\X_g\cdot Y'_y)=\X_g\cdot Y_y\).

\begin{definition}
  \label{def:universal_action}
  Let \(\mathcal{A} \subseteq \Act(F)\) be a full subcategory.
  A \emph{universal action in~\(\mathcal{A}\)} is a terminal object
  of~\(\mathcal{A}\).
  It is unique up to unique isomorphism if it exists.
  For \(\mathcal{A} = \Act(F)\), we call it the \emph{universal
    \(F\)\nb-action}.
\end{definition}

\begin{lemma}
  \label{lem:naturality}
  Let \(f\colon Y\to Y'\) be a continuous map that satisfies
  \ref{def:morphism_1} and~\ref{def:morphism_2}.
  Then~\(f\) satisfies~\ref{def:morphism_3} \textup{(}making it a
  morphism\textup{)} if and only if \(\rho_{Y',g}\circ f=\rho_{Y,g}\)
  for all arrows~\(g\).
\end{lemma}

\begin{proof}
  If \(v=\xi\cdot w\), then \(f(v)=\xi\cdot f(w)\), so
  \(\rho_{Y',g}(f(v))=[\xi]=\rho_{Y,g}(v)\) in any case.
  Let \(v\notin\X_g\cdot Y_y\).
  Then \(\rho_{Y,g}(v)=\infty_{r_Y(v)}\).
  Since \(r_{Y'}(f(v))=r_Y(v)\), the equation
  \(\rho_{Y',g}(f(v))=\rho_{Y,g}(v)\) holds if and only if
  \(f(v)\notin\X_g\cdot Y'_y\).
\end{proof}

\begin{corollary}
  \label{cor:inherit}
  Let \(f\colon Y\to Y'\) be a morphism of \(F\)\nb-pre-actions.
  \begin{enumerate}[label=\textup{(\ref*{cor:inherit}.\arabic*)},
    leftmargin=*,labelindent=0em]
  \item \label{cor:inherit_preimage}%
    If~\(Y'\) is an \(F\)\nb-action, then so is~\(Y\).
  \item \label{cor:inherit_quotient}%
    If~\(Y\) is an \(F\)\nb-action and~\(f\) is a topological
    quotient map, then~\(Y'\) is an \(F\)\nb-action.
  \end{enumerate}
\end{corollary}

\begin{proof}
  Both statements follow from \(\rho_{Y,g}=\rho_{Y',g}\circ f\).
  In~\ref{cor:inherit_quotient}, \(\rho_{Y',g}\) is continuous
  because \(f|_{Y_x}\colon Y_x\to Y'_x\) is a quotient map
  and~\(\rho_{Y,g}\) is continuous.
\end{proof}

\begin{proposition}
  \label{pro:morphism_equivariant}
  A continuous map \(f\colon Y\to Y'\) between \(F\)\nb-pre-actions is a
  morphism if and only if it is \(\IS(F)\)-equivariant.
\end{proposition}

\begin{proof}
  Let~\(f\) be a morphism and let \(\U\subseteq\X_g\) be a slice.
  Since \(f\) preserves anchors, \(\vartheta'(\U)\circ f\) and
  \(f\circ\vartheta(\U)\) both have domain \(r_Y^{-1}(s(\U))\).
  They agree there because \(f\) preserves the actions.
  By Lemma~\ref{lem:canonical_basic} and Lemma~\ref{lem:naturality},
  \[
    f^{-1}(\dom\vartheta'(\U)^*)
    = f^{-1}\rho_{Y',g}^{-1}(\pi_g(\U))
    = \rho_{Y,g}^{-1}(\pi_g(\U))
    = \dom\vartheta(\U)^*.
  \]
  If \(v=\vartheta(\U)(w)\), then \(f(v)=\vartheta'(\U)(f(w))\), so
  \(\vartheta'(\U)^*(f(v))=f(\vartheta(\U)^*(v))\).
  Since the elements \(\Theta(\U)\) and~\(\Theta(\U)^*\)
  generate~\(\IS(F)\), \(f\) is \(\IS(F)\)\nb-equivariant.

  Conversely, let~\(f\) be \(\IS(F)\)-equivariant.
  For an open subset \(W\subseteq\G_x^0\), \ref{lem:slice_S4} gives
  \(f^{-1}(r_{Y'}^{-1}(W))=r_Y^{-1}(W)\).
  This implies that~\(f\) satisfies~\ref{def:morphism_1}.
  Since slices cover~\(\X_g\) and~\(f\) is equivariant for the
  generators~\(\Theta(\U)\), it also satisfies~\ref{def:morphism_2}.

  Finally, \(\X_g\cdot Y_y=\bigcup_\U\dom\vartheta(\U)^*\),
  where~\(\U\) runs through the slices of~\(\X_g\), and similarly
  for~\(Y'\).
  So equivariance for all~\(\Theta(\U)^*\) gives the image
  condition~\ref{def:morphism_3}.
\end{proof}

\subsection{Reduction to generating arrows}
\label{sec:generators}

\begin{proposition}
  \label{pro:generating_arrows}
  Let~\(Y\) be an \(F\)\nb-pre-action and let \(g\colon x\leftarrow y\)
  and \(h\colon y\leftarrow z\) be arrows.
  \begin{enumerate}[label=\textup{(\ref*{pro:generating_arrows}.\arabic*)},
    leftmargin=*,labelindent=0em]
  \item \label{pro:generating_arrows_cont}%
    If \(\rho_{Y,g}\) and \(\rho_{Y,h}\) are continuous, then so is
    \(\rho_{Y,gh}\).
  \item \label{pro:generating_arrows_image}%
    Let \(f\colon Y\to Y'\) be a continuous map to another pre-action
    that satisfies \ref{def:morphism_1}.
    If~\(f\) satisfies \ref{def:morphism_2} and~\ref{def:morphism_3}
    for \(g\) and~\(h\), then it also does so for~\(gh\).
  \end{enumerate}
\end{proposition}

\begin{proof}
  We prove~\ref{pro:generating_arrows_cont} using
  Proposition~\ref{pro:closed_iff_continuous}.
  Let \(K\subseteq \dX_{gh}\) be compact.
  For each element of~\(K\), choose a representative~\(\xi\eta\) with
  \(\xi\in\U\), \(\eta\in\V\) for slices \(\U\subseteq\X_g\),
  \(\V\subseteq\X_h\).
  Then choose compact neighbourhoods \(L_\U\subseteq\U\) of~\(\xi\)
  and \(L_\V\subseteq\V\) of~\(\eta\).
  The sets \(\pi_{gh}(\U'\V')\), with \(\U'\) and~\(\V'\) the
  interiors of \(L_\U\) and~\(L_\V\), are open and cover~\(K\).
  So finitely many of them, indexed by \(j=1,\dotsc,n\), suffice to
  cover~\(K\).

  Let \((v_i)\) be a net in \(K\cdot_{gh}Y_z\) converging to
  \(v\in Y_x\).
  Passing to a subnet, we may fix~\(j\) such that
  \(v_i=\xi_i\cdot(\eta_i\cdot w_i)\) with \(\xi_i\in L_{\U_j}\),
  \(\eta_i\in L_{\V_j}\) and \(w_i\in Y_z\).
  Thus \(v_i=\vartheta(\U_j)(u_i)\) with
  \(u_i\defeq\eta_i\cdot w_i\in \pi_h(L_{\V_j})\cdot_h Y_z\).
  Passing to a further subnet, \(\rho_{Y,g}(v_i)=\pi_g(\xi_i)\)
  converges in the compact set
  \(\pi_g(L_{\U_j})\subseteq\pi_g(\U_j)\).
  Since \(\rho_{Y,g}\) is continuous and \(Z_g\) is Hausdorff, it
  follows that \(\rho_{Y,g}(v)\in\pi_g(\U_j)\), so
  \(v\in\img\vartheta(\U_j)\) by Lemma~\ref{lem:canonical_basic}.
  Hence
  \(u_i=\vartheta(\U_j)^*(v_i)\to
  u_\infty\defeq\vartheta(\U_j)^*(v)\).
  Since \(\pi_h(L_{\V_j})\cdot_h Y_z\) is closed,
  \(u_\infty\in\X_h\cdot Y_z\), and so
  \(v=\vartheta(\U_j)(u_\infty)\in\X_{gh}\cdot Y_z\).
  Since \(\rho_{Y,gh}\) is continuous on the open subset
  \(\X_{gh}\cdot Y_z\) and \(K\) is closed,
  \(\rho_{Y,gh}(v)=\lim\rho_{Y,gh}(v_i)\in K\).
  Thus \(K\cdot_{gh}Y_z\) is closed.

  We prove~\ref{pro:generating_arrows_image}.
  It is clear that~\(g h\) inherits \ref{def:morphism_2} from \(g\)
  and~\(h\).
  It remains to prove
  \(\X_{g h}\cdot Y_z\supseteq f^{-1}(\X_{gh}\cdot Y'_z)\), assuming
  the corresponding properties for \(g\) and~\(h\).
  So assume \(v\in Y_x\) satisfies
  \(f(v)\in\X_{gh}\cdot Y'_z\).
  The latter subset is equal to \(\X_g\cdot(\X_h\cdot Y'_z)\)
  by~\ref{lem:pre-action_compose}.
  Since \(f(v)\in\X_g\cdot Y'_y\), \ref{def:morphism_3} for~\(g\)
  allows us to write \(v=\xi\cdot w\).
  Then \(f(v)=\xi\cdot f(w)=\xi'\cdot w'\) with
  \(w'\in\X_h\cdot Y'_z\).
  By condition~\ref{def:pre-action_fibres}, \(f(w)=\gamma\cdot w'\)
  for some \(\gamma\in\G_y\).
  So \(f(w)\in\X_h\cdot Y'_z\) by~\ref{lem:pre-action_homeo}.
  Then \ref{def:morphism_3} for~\(h\) gives \(w\in\X_h\cdot Y_z\), so
  \(v\in\X_{gh}\cdot Y_z\).
\end{proof}

\begin{corollary}
  \label{cor:generators}
  Let \(A\) be a set of arrows such that every arrow of~\(\Cat\) is a
  composite of arrows in~\(A\) or an identity.
  Then an \(F\)\nb-pre-action~\(Y\) is an \(F\)\nb-action if and only
  if \(\rho_{Y,a}\) is continuous for all \(a\in A\).
  A continuous map satisfying \ref{def:morphism_1} is a morphism if
  and only if it satisfies \ref{def:morphism_2}
  and~\ref{def:morphism_3} for all \(a\in A\)
  and \ref{def:morphism_2} also for all identity arrows.
\end{corollary}

\subsection{A single correspondence}
\label{sec:single}

We use Corollary~\ref{cor:generators} to compare
with~\cite{Meyer:Groupoid_models_relative}.
Let \(\X\colon\G\leftarrow\G\) be a groupoid correspondence.
Let~\(F_\X\) be the diagram of shape~\((\N,+)\) with
\(\X_n\defeq\X^{\circ n}\) and the canonical isomorphisms
\(\mu_{m,n}\), where \(\X^{\circ0}=\G\).
The proof of the following proposition is similar to that of
\cite{Meyer:Diagrams_models}*{Lemma~4.9}.
  
\begin{proposition}
  \label{pro:single_correspondence}
  Restriction to \(\X_0=\G\) and \(\X_1=\X\) is an isomorphism from
  \(\Act(F_\X)\) onto the category of actions of \((\G,\X,\emptyset)\)
  in the sense
  of~\cite{Meyer:Groupoid_models_relative}*{Definition~3.1}.
\end{proposition}

\begin{proof}
  A pre-action of~\(F_\X\) is determined by its restriction to~\(\X\),
  by condition~\ref{def:pre-action_assoc} and surjectivity
  of~\(\mu_{m,n}\).
  Conversely, given the data \(\G\) and~\(\X)\) in
  Definition~\ref{def:pre-action} only for \(0,1\in\N\), we
  define~\(\alpha_{n+1}\) inductively by
  \([\xi,\eta]\cdot w\defeq\xi\cdot(\eta\cdot w)\) for
  \([\xi,\eta]\in\X\circ_\G\X_n\cong\X_{n+1}\).
  This is well defined on the balanced product.
  It is continuous and open because the map
  \(\X\times_{\G^0}\X_n\times_{\G^0}Y\to\X_{n+1}\times_{\G^0}Y\) is an
  open surjection and \((\xi,\eta,w)\mapsto\xi\cdot(\eta\cdot w)\) is
  a composite of continuous open maps.
  Condition~\ref{def:pre-action_assoc} follows from the coherence of
  the~\(\mu_{m,n}\), and~\ref{def:pre-action_fibres} for~\(\X_{n+1}\)
  follows from~\ref{def:pre-action_fibres} for \(\X\) and
  for~\(\X_n\).
  The closedness condition holds trivially for \(\G=\X_0\) and holds
  for~\(\X\) by assumption.
  Then it follows for all \(n\in\N\)
  by~\ref{pro:generating_arrows_cont}.
  So an action of~\(F_\X\) is the same as an action of
  \((\G,\X,\emptyset)\).
  By Corollary~\ref{cor:generators}, \ref{def:morphism_2} holds for
  all \(n\in\N\) once it holds for \(n=0,1\) and \ref{def:morphism_3}
  holds for all \(n\in\N\) once it holds for \(n=1\).
  These conditions are how morphisms are defined
  in~\cite{Meyer:Groupoid_models_relative}.
\end{proof}

\section{Existence of the universal action}
\label{sec:existence}

\begin{lemma}
  \label{lem:quotients}
  Let~\(Y\) be an \(F\)\nb-pre-action and let~\(\sim\) be an
  equivalence relation on~\(Y\) with the following properties for all
  \(t\in\IS(F)\):
  \begin{enumerate}[label=\textup{(\ref*{lem:quotients}.\arabic*)},
    leftmargin=*,labelindent=0em]
  \item \label{lem:quotients_Q1}%
    \(\dom\vartheta(t)\) is \(\sim\)-saturated;
  \item \label{lem:quotients_Q2}%
    if \(v\sim w\) in \(\dom\vartheta(t)\), then
    \(\vartheta(t)(v)\sim\vartheta(t)(w)\).
  \end{enumerate}
  Let \(Q\defeq Y/{\sim}\) with the quotient topology and let
  \(q\colon Y\to Q\) be the quotient map.
  Then:
  \begin{itemize}
  \item there is a unique \(F\)\nb-pre-action on~\(Q\) for which~\(q\) is
    a morphism;
  \item a continuous map \(\varphi\colon Q\to A\) to an
    \(F\)\nb-pre-action is a morphism if and only if \(\varphi\circ q\)
    is;
  \item if~\(Y\) is an \(F\)\nb-action, then so is~\(Q\).
  \end{itemize}
\end{lemma}

\begin{proof}
  Apply~\ref{lem:quotients_Q1} to the unit slices
  \(W\subseteq\G_x^0\).
  Equivalent points then lie in the same~\(Y_x\) and have the same
  anchor, since \(\G_F^0\) is Hausdorff.
  Hence \(Q=\bigsqcup_x q(Y_x)\) with clopen pieces, and there is a
  continuous map \(r_Q\) with \(r_Q\circ q=r_Y\).

  Let \(t\in \IS(F)\) and \(D_t\defeq\dom\vartheta(t)\).
  Since~\(D_t\) is open and saturated, \(q(D_t)\) is open and
  \(q|_{D_t}\colon D_t\to q(D_t)\) is a quotient map.
  By~\ref{lem:quotients_Q2},
  \(\vartheta_Q(t)(q(v))\defeq q(\vartheta(t)(v))\) defines a
  continuous map \(q(D_t)\to q(D_{t^*})\) with inverse
  \(\vartheta_Q(t^*)\).
  We have
  \(q^{-1}(\dom\vartheta_Q(u)\vartheta_Q(t))=\{v\in D_t :
  \vartheta(t)(v)\in D_u\}=D_{u t}\).
  Hence \(\vartheta_Q\) is an action of~\(\IS(F)\) with
  \(q^{-1}(\dom\vartheta_Q(t))=D_t\).

  Conditions \ref{lem:slice_S1}--\ref{lem:slice_S4} descend from~\(Y\)
  to~\(Q\) because \(q\) is surjective and \(r_Q\circ q=r_Y\).
  So Lemma~\ref{lem:slice_description} gives an \(F\)\nb-pre-action
  on~\(Q\).
  By construction, \(q\) is \(\IS(F)\)-equivariant and hence a
  morphism by Proposition~\ref{pro:morphism_equivariant}.
  Equivariance of~\(q\) forces
  \(\vartheta_Q(t)\circ q=q\circ\vartheta(t)\), which proves
  uniqueness.

  If \(\varphi\circ q\) is a morphism, then
  \(\varphi\circ\vartheta_Q(t)\circ q=\vartheta_A(t)\circ \varphi\circ q\) as
  partial maps.
  Since \(q\) is surjective, this implies
  \(\varphi\circ\vartheta_Q(t)=\vartheta_A(t)\circ \varphi\) as partial maps,
  so~\(\varphi\) is a morphism by
  Proposition~\ref{pro:morphism_equivariant}.
  The last claim is~\ref{cor:inherit_quotient}.
\end{proof}

\begin{proposition}
  \label{pro:cocomplete}
  The category \(\Act(F)\) is cocomplete.
\end{proposition}

\begin{proof}
  The disjoint union of a family of \(F\)\nb-actions, with all
  structure defined componentwise, is a coproduct in~\(\PreAct(F)\).
  Its canonical maps are defined componentwise, so it is an
  \(F\)\nb-action.

  Let \(f_0,f_1\colon Y_0\rightrightarrows Y_1\) be morphisms of
  \(F\)\nb-actions, and let~\(\sim\) be the equivalence relation
  on~\(Y_1\) generated by \(f_0(w)\sim f_1(w)\).
  We check \ref{lem:quotients_Q1} and~\ref{lem:quotients_Q2}.
  Since \(f_i^{-1}(\dom\vartheta_1(t))=\dom\vartheta_0(t)\) by
  Proposition~\ref{pro:morphism_equivariant}, the relation
  ``\(v\in\dom\vartheta_1(t)\Leftrightarrow w\in\dom\vartheta_1(t)\)
  for all~\(t\)'' contains the generating pairs, and it is an
  equivalence relation.
  This gives~\ref{lem:quotients_Q1}.
  For~\ref{lem:quotients_Q2}, let \(v\approx w\) mean that \(v\sim w\)
  and \(\vartheta_1(t)(v)\sim\vartheta_1(t)(w)\) whenever
  \(v,w\in\dom\vartheta_1(t)\).
  By~\ref{lem:quotients_Q1}, this is an equivalence relation.
  It contains the generating pairs because
  \(\vartheta_1(t)(f_i(w))=f_i(\vartheta_0(t)(w))\).
  So \({\approx}={\sim}\).

  Lemma~\ref{lem:quotients} now gives an \(F\)\nb-action on
  \(Q=Y_1/{\sim}\) with a morphism~\(q\).
  A morphism \(\varphi\colon Y_1\to A\) with \(\varphi\circ f_0=\varphi\circ f_1\)
  factors uniquely as \(\varphi=\bar \varphi\circ q\) with continuous~\(\bar \varphi\).
  The map \(\bar \varphi\) is a morphism by Lemma~\ref{lem:quotients}.
  So \(q\) is a coequaliser.
  Coproducts and coequalisers give all small colimits.
\end{proof}

\begin{lemma}
  \label{lem:reduced}
  Let~\(Y\) be an \(F\)\nb-action.
  Define \(v\sim w\) if, for all \(t\in\IS(F)\),
  \(v\in\dom\vartheta(t)\Leftrightarrow w\in\dom\vartheta(t)\).
  Then \(Y_{\mathrm{red}}\defeq Y/{\sim}\) is an \(F\)\nb-action,
  the quotient map is a morphism, and the map
  \(Y_{\mathrm{red}}\to\Pot(\IS(F))\),
  \([v]\mapsto\{t : v\in\dom\vartheta(t)\}\), is injective.
\end{lemma}

\begin{proof}
  \ref{lem:quotients_Q1} holds by definition.
  For \(v\in\dom\vartheta(u)\), we have
  \(\vartheta(u)(v)\in\dom\vartheta(t)\) if and only if
  \(v\in\dom\vartheta(t u)\), which gives~\ref{lem:quotients_Q2}.
  Now apply Lemma~\ref{lem:quotients}.
  The injectivity statement is the definition of~\(\sim\).
\end{proof}

\begin{theorem}
  \label{the:universal_existence}
  Any diagram of locally compact groupoid correspondences has a
  universal action.
\end{theorem}

\begin{proof}
  Let~\(\Phi\) be the set of all \(F\)\nb-actions
  whose underlying set is a subset of \(\Pot(\IS(F))\).
  By Lemma~\ref{lem:reduced}, every \(F\)\nb-action
  has a morphism to an object isomorphic to a member of~\(\Phi\).
  So \(\Phi\) is weakly terminal.
  The category \(\Act(F)\) is locally small and cocomplete by
  Proposition~\ref{pro:cocomplete}.
  A locally small, cocomplete category with a weakly terminal set has
  a terminal object
  (see~\cite{Ko-Meyer:Groupoid_models}*{Lemma~3.1}).
\end{proof}

Let~\(\Omega\) be the universal action and let \(\Omega\rtimes\IS(F)\)
be the transformation groupoid of the action of \(\IS(F)\)
on~\(\Omega\) (called groupoid of germs
in~\cite{Exel:Inverse_combinatorial}).

\begin{definition}
  Let \(\mathcal{A} \subseteq \Act(F)\) be a full subcategory closed
  under isomorphism.
  A \emph{groupoid model for~\(\mathcal{A}\)} is an \'etale
  groupoid~\(\Hgr\) with an isomorphism between~\(\mathcal{A}\) and
  the category of \(\Hgr\)\nb-actions on topological spaces, with
  \(\Hgr\)\nb-equivariant continuous maps, which commutes with the
  forgetful functors to the category of topological spaces.
\end{definition}

We allow actions on spaces that fail to be locally compact, and we
also allow that the object space of a groupoid model fails to be
locally compact Hausdorff.

\begin{theorem}
  \label{the:groupoid_model}
  The \'etale groupoid \(\Omega\rtimes\IS(F)\) is a groupoid model for
  \(F\)\nb-actions.
\end{theorem}

\begin{proof}
  We must prove that for every topological space~\(Y\), actions of
  \(\Omega\rtimes\IS(F)\) on~\(Y\) correspond naturally and
  bijectively to \(F\)\nb-actions on~\(Y\), in such a way that
  \(\Omega\rtimes\IS(F)\)-equivariant maps are identified with
  morphisms of \(F\)\nb-actions.

  By \cite{Meyer:Diagrams_models}*{Proposition~5.11}, an action of
  \(\Omega\rtimes\IS(F)\) on~\(Y\) is equivalent to an
  action~\(\vartheta_Y\) of~\(\IS(F)\) on~\(Y\) with a continuous,
  \(\IS(F)\)-equivariant map \(\varphi\colon Y\to\Omega\).
  Given such data, let \(r_Y\defeq r_\Omega\circ\varphi\) and
  \(Y_x\defeq\varphi^{-1}(\Omega_x)\).
  Then
  \(\dom\vartheta_Y(\Theta(\U))=\varphi^{-1}(\dom\vartheta_\Omega(\Theta(\U)))\)
  and \(r_Y\circ\vartheta(\U)=\U^\dagger\circ r_Y\) hold because the
  analogous statements hold for~\(\Omega\) and~\(\varphi\) is
  equivariant.
  This gives~\ref{lem:slice_S1}.
  Conditions \ref{lem:slice_S2} and~\ref{lem:slice_S3} hold because
  \(\vartheta_Y\) is a homomorphism.
  Condition~\ref{lem:slice_S4} holds because idempotents act by
  identity maps on their domains.
  So \(Y\) is an \(F\)\nb-pre-action.
  The map~\(\varphi\) is a morphism by
  Proposition~\ref{pro:morphism_equivariant}, and then~\(Y\) is an
  \(F\)\nb-action by~\ref{cor:inherit_preimage}.
  Moreover, the map~\(\varphi\) is unique~\(\Omega\) is terminal.

  Conversely, an \(F\)\nb-action~\(Y\) induces an action of the
  inverse semigroup \(\IS(F)\), and the unique morphism to the
  universal action~\(\Omega\) is \(\IS(F)\)\nb-equivariant by
  Proposition~\ref{pro:morphism_equivariant}.
  This gives an action of \(\Omega\rtimes\IS(F)\).
  The maps between actions of \(\Omega\rtimes\IS(F)\) and~\(F\)
  on~\(Y\) are easily seen to be inverse to each other.
\end{proof}

\begin{remark}
  The proof of Theorem~\ref{the:groupoid_model} needs that the
  category of \(F\)\nb-actions is cocomplete.
  Theorem~\ref{the:groupoid_model} implies that the category of
  \(F\)\nb-actions is complete because the category of actions of an
  \'etale groupoid~\(\Hgr\) is complete.
  This is shown by checking that the forgetful functor to the category
  of \(\Hgr^0\)\nb-spaces creates limits.
  In particular, the fibre product of spaces over~\(\Hgr^0\) with the
  induced action is a product in the category of groupoid actions, and
  the usual equaliser of a pair of continuous maps with the restricted
  action is an equaliser.
\end{remark}

\section{Stone--\v{C}ech extension and local compactness}
\label{sec:Stone-Cech_extension}

Let~\(Y\) be an \(F\)\nb-action and let
\[
  \beta Y\defeq\beta_{\G_F^0}Y=\bigsqcup_{x}\beta_{\G_x^0}Y_x
\]
be its Stone--\v{C}ech compactification over~\(\G_F^0\), where the
second equality uses~\ref{pro:Stone-Cech_restrict}.
There are continuous maps \(r_{\beta}\colon\beta Y\to\G_F^0\) and
\(\iota\colon Y\to\beta Y\), and the latter has dense image.
We write~\(\beta Y_x\) for the component over~\(\G_x^0\).

Recall that~\(Z_g\) for an arrow \(g\colon x\leftarrow y\) in~\(\Cat\)
is a Hausdorff and proper \(\G_x^0\)\nb-space
by~\ref{pro:Z_Hausdorff}.
Since~\(Y\) carries an \(F\)\nb-action, the map~\(\rho_{Y,g}\) is
continuous.
So \ref{pro:Stone-Cech_extend} gives a unique continuous map
\(\bar\rho_g\colon\beta Y_x\to Z_g\) with
\(\bar\rho_g\circ\iota=\rho_{Y,g}\).
It satisfies \(p_g\circ\bar\rho_g=r_\beta\).

\begin{lemma}
  \label{lem:restriction_rho}
  Let \(Y\) be an \(F\)\nb-action, \(g\colon x\leftarrow y\), and let
  \(V\subseteq Z_g\) be open.
  Then~\(\iota\) induces a homeomorphism of \(V\)-spaces
  \(\beta_V(\rho_{Y,g}^{-1}(V))\cong\bar\rho_g^{-1}(V)\).
\end{lemma}

\begin{proof}
  We apply \ref{pro:Stone-Cech_base_change} to the proper map
  \(p_g\colon Z_g\to\G_x^0\) and \(r_1=\rho_{Y,g}\) to identify
  \(\beta_{Z_g}Y_x\) with~\(\beta Y_x\).
  Under this identification, the anchor map becomes~\(\bar\rho_g\).
  Now apply~\ref{pro:Stone-Cech_restrict}.
\end{proof}

\begin{proposition}
  \label{pro:extend_slices}
  Let \(Y\) be an \(F\)\nb-action and let \(\U\subseteq\X_g\) be a
  slice, \(g\colon x\leftarrow y\).
  Then~\(\vartheta(\U)\) extends uniquely to a partial homeomorphism
  \[
    \bar\vartheta(\U)\colon r_\beta^{-1}(s(\U))\congto\bar\rho_g^{-1}(\pi_g(\U))
  \]
  from an open subset of~\(\beta Y_y\) onto an open subset
  of~\(\beta Y_x\).
  In addition,
  \[
    \bar\rho_g\circ\bar\vartheta(\U)=\U_*\circ r_\beta,\qquad
    r_\beta\circ\bar\vartheta(\U)=\U^\dagger\circ r_\beta,
  \]
  and the equations
  \(\bar\vartheta(\U)\circ\iota=\iota\circ\vartheta(\U)\) and
  \(\bar\vartheta(\U)^*\circ\iota=\iota\circ\vartheta(\U)^*\) hold as
  partial maps.
\end{proposition}

\begin{proof}
  Let \(D_1\defeq r_Y^{-1}(s(\U))\), viewed as an \(s(\U)\)-space
  via~\(r_Y\).
  Let \(D_2\defeq\img\vartheta(\U)=\rho_{Y,g}^{-1}(\pi_g(\U))\), viewed
  as a \(\pi_g(\U)\)-space via~\(\rho_{Y,g}\).
  By Lemma~\ref{lem:canonical_basic}, \(\vartheta(\U)\colon D_1\to D_2\)
  is a homeomorphism over the homeomorphism
  \(\U_*\colon s(\U)\to\pi_g(\U)\).
  Lemma~\ref{lem:extend_homeo} gives a homeomorphism
  \(\bar\vartheta(\U)\colon \beta_{s(\U)}D_1\to\beta_{\pi_g(\U)}D_2\).
  By~\ref{pro:Stone-Cech_restrict} and
  Lemma~\ref{lem:restriction_rho}, the domain and codomain
  of~\(\bar\vartheta(\U)\) are \(r_\beta^{-1}(s(\U))\) and
  \(\bar\rho_g^{-1}(\pi_g(\U))\), respectively.

  The identity \(\bar\rho_g\circ\bar\vartheta(\U)=\U_*\circ r_\beta\)
  is part of Lemma~\ref{lem:extend_homeo}.
  Composing it with~\(p_g\) gives
  \(r_\beta\circ\bar\vartheta(\U)=\U^\dagger\circ r_\beta\).
  The domain equalities
  \[
    \iota^{-1}(r_\beta^{-1}(s(\U)))=D_1,\qquad
    \iota^{-1}(\bar\rho_g^{-1}(\pi_g(\U)))=D_2
  \]
  give the equalities as partial maps.
  Uniqueness holds because \(\iota(D_1)\) is dense in the open set
  \(r_\beta^{-1}(s(\U))\) and \(\beta Y\) is Hausdorff.
\end{proof}

\begin{proposition}
  \label{pro:extended_relations}
  The partial homeomorphisms \(\bar\vartheta(\U)\) for
  \(\U\in\Sl(F)\) satisfy \ref{lem:slice_S1}--\ref{lem:slice_S4} for
  the anchor map~\(r_\beta\).
\end{proposition}

\begin{proof}
  The condition~\ref{lem:slice_S1} is contained in
  Proposition~\ref{pro:extend_slices}.
  For~\ref{lem:slice_S2}, let \(\U\subseteq\X_g\), \(\V\subseteq\X_h\)
  with \(g,h\) composable.
  By \ref{lem:slice_S1} and~\eqref{eq:source_products},
  \[
    \dom\bigl(\bar\vartheta(\U)\bar\vartheta(\V)\bigr)
    = r_\beta^{-1}\{u\in s(\V) : \V^\dagger(u)\in s(\U)\}
    = r_\beta^{-1}(s(\U\V)) = \dom\bar\vartheta(\U\V);
  \]
  if \(g,h\) are not composable, both domains are empty.
  The maps \(\bar\vartheta(\U\V)\) and
  \(\bar\vartheta(\U)\bar\vartheta(\V)\) agree on the dense subset
  \(\iota(r_Y^{-1}(s(\U\V)))\) of this open set, and their target is
  Hausdorff.
  So \(\bar\vartheta(\U\V)=\bar\vartheta(\U)\bar\vartheta(\V)\).

  For~\ref{lem:slice_S3}, let \(\U,\V\subseteq\X_g\).
  Proposition~\ref{pro:extend_slices} implies that
  \(\bar\vartheta(\V)(w)\in
  \dom\bar\vartheta(\U)^*=\bar\rho_g^{-1}(\pi_g(\U))\) if and only if
  \(\V_*(r_\beta(w))\in\pi_g(\U)\).
  So \(\bar\vartheta(\U)^*\bar\vartheta(\V)\) and
  \(\bar\vartheta(\bbr{\U\mid\V})\) have the same domain.
  They agree on a dense subset as before.

  For~\ref{lem:slice_S4}, the identity map on \(r_Y^{-1}(W)\) extends
  to the identity map on \(r_\beta^{-1}(W)\), so~\ref{lem:slice_S4}
  follows from the uniqueness in Proposition~\ref{pro:extend_slices}.
\end{proof}

\begin{theorem}
  \label{the:extension}
  Let \(Y\) be an \(F\)\nb-action.
  There is a unique \(F\)\nb-action on~\(\beta Y\) for which
  \(\iota\colon Y\to\beta Y\) is a morphism.
  Its anchor map is~\(r_\beta\), slices act by the
  maps~\(\bar\vartheta(\U)\), and its canonical maps are
  the~\(\bar\rho_g\).
\end{theorem}

\begin{proof}
  Lemma~\ref{lem:slice_description} and
  Proposition~\ref{pro:extended_relations} give an \(F\)\nb-pre-action
  on~\(\beta Y\).
  For \(g\colon x\leftarrow y\),
  \(\X_g\cdot\beta
  Y_y=\bigcup_\U\img\bar\vartheta(\U)=\bar\rho_g^{-1}(\dX_g)\).
  If \(v=\bar\vartheta(\U)(w)\), then
  \(\rho_{\beta Y,g}(v) = \U_*(r_\beta(w))=\bar\rho_g(v)\).
  If \(v\notin\X_g\cdot\beta Y_y\), then
  \(\bar\rho_g(v)\in Z_g\setminus\dX_g=\infty_{\G_x^0}\) and
  \(p_g(\bar\rho_g(v))=r_\beta(v)\), so
  \(\bar\rho_g(v)=\infty_{r_\beta(v)}\).
  Thus \(\bar\rho_g\) is the canonical map.
  It is continuous, so \(\beta Y\) is an \(F\)\nb-action.

  By Proposition~\ref{pro:extend_slices}, \(\iota\) is
  \(\IS(F)\)-equivariant, so it is a morphism by
  Proposition~\ref{pro:morphism_equivariant}.
  If another \(F\)\nb-action on \(\beta Y\) makes~\(\iota\) a
  morphism, then its anchor agrees with~\(r_\beta\) on~\(\iota(Y)\)
  and hence everywhere.
  Its slice maps then have the domains \(r_\beta^{-1}(s(\U))\) and
  extend the~\(\vartheta(\U)\).
  So they coincide with the maps~\(\bar\vartheta(\U)\) because the
  extension is unique by Proposition~\ref{pro:extend_slices}.
\end{proof}

\begin{proposition}
  \label{pro:reflection}
  Let \(f\colon Y\to P\) be a morphism from an \(F\)\nb-action to an
  \(F\)\nb-action that is Hausdorff and proper over~\(\G_F^0\).
  There is a unique morphism \(\tilde f\colon\beta Y\to P\) with
  \(\tilde f\circ\iota=f\).
  Thus~\(\beta\) is a reflector onto the full subcategory of Hausdorff
  and proper \(F\)\nb-actions.
\end{proposition}

\begin{proof}
  \ref{pro:Stone-Cech_extend} gives a unique continuous
  \(\G_F^0\)-map~\(\tilde f\) extending~\(f\).
  By Lemma~\ref{lem:naturality}, \(\rho_{P,g}\circ\tilde f\) and
  \(\bar\rho_g\) agree on~\(\iota(Y_x)\), hence everywhere.
  Therefore,
  \[
    \tilde f^{-1}(\dom\vartheta_P(\U)^*)=\bar\rho_g^{-1}(\pi_g(\U))
    =\dom\bar\vartheta(\U)^*.
  \]
  Also \(\tilde f^{-1}(\dom\vartheta_P(\U))=\dom\bar\vartheta(\U)\)
  because \(\tilde f\) preserves anchors.
  On these domains, the maps \(\tilde f\circ\bar\vartheta(\U)^{(*)}\)
  and \(\vartheta_P(\U)^{(*)}\circ\tilde f\) agree on the dense image
  of~\(Y\), and hence everywhere because~\(P\) is Hausdorff.
  Thus \(\tilde f\) is \(\IS(F)\)-equivariant and a morphism by
  Proposition~\ref{pro:morphism_equivariant}.
\end{proof}

\begin{theorem}
  \label{the:proper_characterisation}
  Let \(Y\) be an \(F\)\nb-pre-action.
  The following are equivalent:
  \begin{enumerate}[label=\textup{(\ref*{the:proper_characterisation}.\arabic*)},
    leftmargin=*,labelindent=0em]
  \item \label{the:proper_characterisation_action}%
    \(Y\) is an \(F\)\nb-action;
  \item \label{the:proper_characterisation_beta}%
    there is an \(F\)\nb-action on \(\beta Y\) for
    which~\(\iota\) is a morphism;
  \item \label{the:proper_characterisation_proper}%
    there is a morphism from~\(Y\) to an \(F\)\nb-action that is
    Hausdorff and proper over~\(\G_F^0\).
  \end{enumerate}
\end{theorem}

\begin{proof}
  \ref{the:proper_characterisation_action}\(\Rightarrow\)%
  \ref{the:proper_characterisation_beta} is
  Theorem~\ref{the:extension}, and
  \ref{the:proper_characterisation_beta}\(\Rightarrow\)%
  \ref{the:proper_characterisation_proper} is trivial.
  The implication
  \ref{the:proper_characterisation_proper}\(\Rightarrow\)%
  \ref{the:proper_characterisation_action}
  follows from~\ref{cor:inherit_preimage}.
\end{proof}

\begin{theorem}
  \label{the:universal_proper}
  The universal action~\(\Omega\) of any diagram of locally compact
  groupoid correspondences is locally compact Hausdorff and its anchor
  map \(r_\Omega\colon\Omega\to\G_F^0\) is proper.
\end{theorem}

\begin{proof}
  Since~\(\Omega\) is terminal, there is a morphism
  \(q\colon\beta\Omega\to\Omega\) and
  \(q\circ\iota=\mathrm{id}_\Omega\).
  The maps \(\iota\circ q\) and \(\mathrm{id}_{\beta\Omega}\) agree on
  the dense subset \(\iota(\Omega)\) of the Hausdorff
  space~\(\beta\Omega\).
  So they are equal.
  Thus \(\Omega \cong \beta\Omega\), and the latter is locally compact
  Hausdorff and proper over~\(\G_F^0\).
\end{proof}

\begin{corollary}
  \label{cor:universal_proper}
  The following hold:
  \begin{enumerate}[label=\textup{(\ref*{cor:universal_proper}.\arabic*)},
    leftmargin=*,labelindent=0em]
  \item \label{cor:universal_proper_rho}%
    each canonical map \(\rho_{\Omega,g}\colon\Omega_x\to Z_g\)
    is proper;
  \item \label{cor:universal_proper_compact}%
    \(K\cdot_g\Omega_y\) is compact for every compact
    \(K\subseteq \dX_g\);
  \item \label{cor:universal_proper_base}%
    if \(\G_x^0\) is compact, then so is \(\Omega_x\);
  \item \label{cor:universal_proper_groupoid}%
    the groupoid model \(\Omega\rtimes\IS(F)\) is an \'etale groupoid
    with locally compact Hausdorff object space.
  \end{enumerate}
\end{corollary}

\begin{proof}
  For a compact subset \(L\subseteq Z_g\), the set
  \(\rho_{\Omega,g}^{-1}(L)\) is closed and contained in the compact
  set \(r_\Omega^{-1}(p_g(L))\).
  This proves~\ref{cor:universal_proper_rho},
  and~\ref{cor:universal_proper_compact} is the special case \(L=K\).
  The remaining statements \ref{cor:universal_proper_base}
  and~\ref{cor:universal_proper_groupoid} are clear.
\end{proof}

\section{Restriction to invariant subsets}
\label{sec:invariant}

In the next sections, we are going to define variants of the groupoid
model where we impose two types of extra conditions on the actions.
Both conditions are of a special form that implies that the universal
actions with the extra properties are just restrictions of the
universal action~\(\Omega\) to certain invariant subsets.
In this section, we develop the common theory for both cases.
Throughout, \(\vartheta\) denotes the action of~\(\IS(F)\) on an
\(F\)\nb-pre-action~\(Y\) from Lemma~\ref{lem:slice_description}.

\begin{definition}
  \label{def:invariant}
  Let~\(Y\) be an \(F\)\nb-pre-action.
  A subset \(A\subseteq Y\) is \emph{invariant} if
  \(\vartheta(t)(A\cap\dom\vartheta(t))\subseteq A\) for all
  \(t\in\IS(F)\).
  For \(B\subseteq Y\), let
  \[
    \IS(F)\cdot B\defeq \bigcup_{t\in\IS(F)}
    \vartheta(t)(B\cap\dom\vartheta(t)).
  \]
\end{definition}

Since \(\IS(F)\) is closed under the involution and
\(\vartheta(t^*)=\vartheta(t)^{-1}\), a subset~\(A\) is invariant if
and only if, for all \(t\in\IS(F)\) and \(v\in\dom\vartheta(t)\):
\(v\in A\Leftrightarrow\vartheta(t)(v)\in A\).
In particular, the complement of an invariant subset is invariant.
Since \(\IS(F)\) is generated by the elements~\(\Theta(\U)\) and
\(\vartheta(\U)(w)=\xi\cdot w\) for the unique \(\xi\in\U\) with
\(s(\xi)=r_Y(w)\), a subset \(A\subseteq Y\) is invariant if and only
if \(w\in A\Leftrightarrow \xi\cdot w\in A\) for all arrows
\(g\colon x\leftarrow y\) and all
\((\xi,w)\in\X_g\times_{s,\G_y^0,r_Y}Y_y\).

\begin{lemma}
  \label{lem:largest_invariant}
  Let~\(Y\) be an \(F\)\nb-pre-action.
  \begin{enumerate}[label=\textup{(\ref*{lem:largest_invariant}.\arabic*)},
    leftmargin=*,labelindent=0em]
  \item \label{lem:largest_invariant_saturation}%
    For \(B\subseteq Y\), \(\IS(F)\cdot B\) is the smallest invariant
    subset of~\(Y\) containing~\(B\).
    It is open if~\(B\) is open.
  \item \label{lem:largest_invariant_largest}%
    For \(C\subseteq Y\), \(Y\setminus \IS(F)\cdot(Y\setminus C)\) is
    the largest invariant subset of~\(Y\) contained in~\(C\).
    It is closed if~\(C\) is closed.
  \end{enumerate}
\end{lemma}

\begin{proof}
  The unit space~\(\G_x^0\) is a slice of \(\X_{1_x}=\G_x\), and
  \(\vartheta(\G_x^0)\) is the identity map on~\(Y_x\)
  by~\ref{lem:slice_S4}.
  Hence \(B\subseteq\IS(F)\cdot B\).
  The set \(\IS(F)\cdot B\) is invariant because
  \(\vartheta(u)\vartheta(t)=\vartheta(ut)\), and every invariant
  subset containing~\(B\) contains it.
  If~\(B\) is open, then so is each
  \(\vartheta(t)(B\cap\dom\vartheta(t))\) because~\(\vartheta(t)\) is
  a homeomorphism between open subsets.
  This proves~\ref{lem:largest_invariant_saturation}.
  An invariant subset~\(A\) is contained in~\(C\) if and only if its
  invariant complement contains \(Y\setminus C\) or, equivalently,
  \(\IS(F)\cdot(Y\setminus C)\).
  This implies~\ref{lem:largest_invariant_largest}.
\end{proof}

\begin{lemma}
  \label{lem:restrict}
  Let~\(Y\) be an \(F\)\nb-pre-action and let \(A\subseteq Y\) be
  invariant.
  Let \(A_x\defeq A\cap Y_x\) and equip~\(A\) with the subspace
  topology, the restricted anchor map, and the restrictions of the
  maps~\(\alpha_g\).
  This is an \(F\)\nb-pre-action, and
  \(\X_g\cdot A_y=(\X_g\cdot Y_y)\cap A\) and
  \(\rho_{A,g}=\rho_{Y,g}|_{A_x}\) for all arrows
  \(g\colon x\leftarrow y\).
  If~\(Y\) is an \(F\)\nb-action, then so is~\(A\).
  The inclusion map \(A\to Y\) is a morphism, and a map
  \(f\colon Y''\to A\) from another \(F\)\nb-pre-action is a morphism
  if and only if its composite with the inclusion map is a morphism.
\end{lemma}

\begin{proof}
  Since~\(A\) is invariant,
  \(\X_g\times_{s,\G_y^0,r_Y}A_y=\alpha_g^{-1}(A_x)\).
  It follows that~\(\alpha_g\) restricts to a continuous map
  \(\X_g\times_{s,\G_y^0,r_Y}A_y\to A_x\).
  In addition, this map is open because any open subset of
  \(\X_g\times_{s,\G_y^0,r_Y}A_y\) is of the form
  \(O \cap \X_g\times_{s,\G_y^0,r_Y}A_y = O \cap \alpha_g^{-1}(A_x)\)
  for an open subset \(O \subseteq \X_g\times_{s,\G_y^0,r_Y} Y_y\) and
  \(\alpha_g(O\cap\alpha_g^{-1}(A_x))=\alpha_g(O)\cap A_x\) is
  relatively open in~\(A_x\).
  The conditions in Definition~\ref{def:pre-action} are inherited
  from~\(Y\).
  The equality \(\alpha_g^{-1}(A_x)=\X_g\times_{s,\G_y^0,r_Y}A_y\)
  also gives \(\X_g\cdot A_y=(\X_g\cdot Y_y)\cap A\), and this implies
  \(\rho_{A,g}=\rho_{Y,g}|_{A_x}\).
  So the canonical maps of~\(A\) are continuous if those of~\(Y\) are.
  The inclusion map satisfies \ref{def:morphism_1}
  and~\ref{def:morphism_2} trivially and~\ref{def:morphism_3} because
  \(\X_g\cdot A_y=(\X_g\cdot Y_y)\cap A\).
  For the same reason, the conditions in Definition~\ref{def:morphism}
  for \(f\colon Y''\to A\) are equivalent to those for its composite
  with the inclusion map.
  Continuity is also equivalent because~\(A\) carries the subspace
  topology.
\end{proof}

\begin{lemma}
  \label{lem:image_invariant}
  Let \(f\colon Y\to Y'\) be a morphism of \(F\)\nb-pre-actions.
  Then \(f(Y)\) is an invariant subset of~\(Y'\).
\end{lemma}

\begin{proof}
  Let \(t\in\IS(F)\) and \(v\in Y\) with
  \(f(v)\in\dom\vartheta'(t)\).
  By Proposition~\ref{pro:morphism_equivariant},
  \(v\in\dom\vartheta(t)\) and
  \(\vartheta'(t)(f(v))=f(\vartheta(t)(v))\in f(Y)\).
\end{proof}

\begin{definition}
  \label{def:pointwise}
  A \emph{pointwise condition}~\(\Sigma\) on \(F\)\nb-actions assigns
  to each \(F\)\nb-action~\(Y\) a subset \(\Sigma(Y)\subseteq Y\) such
  that \(f^{-1}(\Sigma(Y'))=\Sigma(Y)\) for every morphism
  \(f\colon Y\to Y'\) of \(F\)\nb-actions.
  An \(F\)\nb-action~\(Y\) \emph{satisfies~\(\Sigma\)} if
  \(\Sigma(Y)=Y\).
  Let \(\Act_\Sigma(F)\subseteq\Act(F)\) be the full subcategory of
  \(F\)\nb-actions that satisfy~\(\Sigma\).
  For an \(F\)\nb-action~\(Y\), let \(Y_\Sigma\subseteq Y\) be the
  largest invariant subset contained in \(\Sigma(Y)\), equipped with
  the \(F\)\nb-action of Lemma~\ref{lem:restrict}.
\end{definition}

If \(A\subseteq Y\) is invariant, then the inclusion map is a morphism
by Lemma~\ref{lem:restrict}, and so \(\Sigma(A)=A\cap\Sigma(Y)\).
Thus~\(A\) satisfies~\(\Sigma\) if and only if
\(A\subseteq\Sigma(Y)\).
So~\(Y_\Sigma\) is the largest invariant subset of~\(Y\) on which the
restricted action satisfies~\(\Sigma\).
The intersection of two pointwise conditions is again a pointwise
condition.

\begin{proposition}
  \label{pro:coreflection}
  Let~\(\Sigma\) be a pointwise condition and let~\(Y\) be an
  \(F\)\nb-action.
  Then \(Y_\Sigma\) satisfies~\(\Sigma\).
  If~\(A\) is an \(F\)\nb-action satisfying~\(\Sigma\), then every
  morphism \(A\to Y\) factors uniquely through a morphism
  \(A\to Y_\Sigma\).
  Thus \(Y\mapsto Y_\Sigma\) is right adjoint to the inclusion
  functor \(\Act_\Sigma(F)\to\Act(F)\).
\end{proposition}

\begin{proof}
  The first claim follows from the remarks after
  Definition~\ref{def:pointwise}.
  Let \(f\colon A\to Y\) be a morphism.
  Then \(f^{-1}(\Sigma(Y))=\Sigma(A)=A\), so
  \(f(A)\subseteq\Sigma(Y)\).
  Since \(f(A)\) is invariant by Lemma~\ref{lem:image_invariant},
  \(f(A)\subseteq Y_\Sigma\).
  By Lemma~\ref{lem:restrict}, the corestriction of~\(f\) is a
  morphism \(A\to Y_\Sigma\).
  It is unique because the inclusion map is injective.
\end{proof}

\begin{theorem}
  \label{the:restricted_universal}
  Let~\(\Sigma\) be a pointwise condition and let \(\Omega\) be the
  universal \(F\)\nb-action.
  Define \(\Omega_\Sigma\subseteq \Omega\) and the \(F\)\nb-action on
  it as above.
  \begin{enumerate}[label=\textup{(\ref*{the:restricted_universal}.\arabic*)},
    leftmargin=*,labelindent=0em]
  \item \label{the:restricted_universal_terminal}%
    \(\Omega_\Sigma\) is a universal action in \(\Act_\Sigma(F)\).
  \item \label{the:restricted_universal_model}%
    The transformation groupoid \(\Omega_\Sigma\rtimes\IS(F)\) is the
    restriction of \(\Omega\rtimes\IS(F)\) to the invariant subset
    \(\Omega_\Sigma\) of its object space.
    It is a groupoid model for \(F\)\nb-actions
    satisfying~\(\Sigma\).
  \item \label{the:restricted_universal_closed}%
    \(\Omega_\Sigma\) is Hausdorff.
    If \(\Sigma(\Omega)\) is closed in~\(\Omega\), then
    \(\Omega_\Sigma\) is closed in~\(\Omega\) and locally compact
    Hausdorff, its anchor map is proper, and the statements in
    Corollary~\textup{\ref{cor:universal_proper}} hold
    for~\(\Omega_\Sigma\).
  \end{enumerate}
\end{theorem}

\begin{proof}
  Let~\(A\) be an \(F\)\nb-action satisfying~\(\Sigma\).
  By Proposition~\ref{pro:coreflection}, morphisms
  \(A\to\Omega_\Sigma\) correspond bijectively to morphisms
  \(A\to\Omega\), and there is exactly one of the latter.
  This proves~\ref{the:restricted_universal_terminal}.

  The germs of the restricted action of~\(\IS(F)\) on the invariant
  subset~\(\Omega_\Sigma\) are exactly the germs of the action
  on~\(\Omega\) at points of~\(\Omega_\Sigma\), and the topologies
  agree.
  This gives the first claim in~\ref{the:restricted_universal_model}.
  The proof of Theorem~\ref{the:groupoid_model} shows that an action
  of \(\Omega_\Sigma\rtimes\IS(F)\) on~\(Y\) is equivalent to an
  \(F\)\nb-pre-action on~\(Y\) with a morphism
  \(\varphi\colon Y\to\Omega_\Sigma\).
  Then~\(Y\) is an \(F\)\nb-action by~\ref{cor:inherit_preimage}, and
  \(\Sigma(Y)=\varphi^{-1}(\Sigma(\Omega_\Sigma))=Y\).
  Conversely, an \(F\)\nb-action satisfying~\(\Sigma\) has a unique
  morphism to~\(\Omega_\Sigma\)
  by~\ref{the:restricted_universal_terminal}.
  The rest of the proof of Theorem~\ref{the:groupoid_model} carries
  over.

  The space~\(\Omega\) is Hausdorff by
  Theorem~\ref{the:universal_proper}, and so is its
  subspace~\(\Omega_\Sigma\).
  If \(\Sigma(\Omega)\) is closed, then so is~\(\Omega_\Sigma\) by
  Lemma~\ref{lem:largest_invariant}.
  A closed subspace of a locally compact Hausdorff space is locally
  compact Hausdorff, and the restriction of a proper map to a closed
  subspace remains proper.
  This applies to the anchor map and to the canonical maps, which are
  restrictions of those of~\(\Omega\) by Lemma~\ref{lem:restrict}.
  For compact \(K\subseteq\dX_g\), the set
  \(K\cdot_g(\Omega_\Sigma)_y=(K\cdot_g\Omega_y)\cap\Omega_\Sigma\) is
  closed in a compact set and hence compact.
\end{proof}

We highlight that \(\Sigma(Y)\) need not be invariant (see Examples
\ref{exa:covering_not_invariant} and~\ref{exa:Nica_N2}), so
that~\(Y_\Sigma\) may be much smaller than \(\Sigma(Y)\).
The approach by showing that \(\Sigma(\Omega)\) is closed
in~\(\Omega\) is the only method we know for proving
that~\(\Omega_\Sigma\) is locally compact Hausdorff.

\section{Covering conditions}
\label{sec:covering}

\begin{definition}
  \label{def:covariance_family}
  A \emph{covariance family} for~\(F\) is a family \(\Rb=(\Rel_g)_g\)
  of \(\G_x\)\nb-invariant open subsets \(\Rel_g\subseteq\G_x^0\),
  where~\(g\) runs through the set of arrows \(g\colon x\leftarrow y\)
  of~\(\Cat\).
  We call~\(F\) \emph{relatively proper with respect to~\(\Rb\)} if,
  for each arrow \(g\colon x\leftarrow y\), the restriction
  \(r_{g*}|\colon r_{g*}^{-1}(\Rel_g)\to\Rel_g\) is proper.
\end{definition}

No compatibility between \(\Rel_g\), \(\Rel_h\) and~\(\Rel_{gh}\) is
required.
We assume~\(\Rel_g\) to be invariant because relative properness and
the covering condition below pass from~\(\Rel_g\) to its
\(\G_x\)\nb-orbit.
Let \(\Rb_{\max}\defeq(\G_x^0)_{g\colon x\leftarrow y}\).
Relative properness with respect to~\(\Rb_{\max}\) means that~\(F\) is
proper.
A proper groupoid correspondence such as the identity correspondence
is relatively proper with respect to any open invariant subset.
If \(\Rel_g = \emptyset\), then relative properness is vacuously
satisfied.

Given a covariance family~\(\Rb\), let
\(Z_{g,\Rb}\defeq Z_g\setminus\infty_{\Rel_g}\).

\begin{lemma}
  \label{lem:ZR_closed}
  Let~\(\Rb\) be a covariance family and \(g\colon x\leftarrow y\) an
  arrow in~\(\Cat\).
  The following are equivalent:
  \begin{enumerate}[label=\textup{(\ref*{lem:ZR_closed}.\arabic*)},
    leftmargin=*,labelindent=0em]
  \item \label{lem:ZR_closed_proper}%
    the map \(r_{g*}\colon \dX_g \to \G_x^0\) restricts to a proper map
    \(r_{g*}^{-1}(\Rel_g)\to\Rel_g\);
  \item \label{lem:ZR_closed_closed}%
    \(Z_{g,\Rb}\) is closed in~\(Z_g\);
  \item \label{lem:ZR_closed_pg}%
    the restriction \(p_g\colon Z_{g,\Rb}\to\G_x^0\) is proper.
  \end{enumerate}
\end{lemma}

\begin{proof}
  If~\(Z_{g,\Rb}\) is closed, then the restriction of the proper
  map~\(p_g\) to it is proper.
  So \ref{lem:ZR_closed_closed} implies~\ref{lem:ZR_closed_pg}.
  Conversely, assume~\ref{lem:ZR_closed_pg} and let~\(z\) be in the
  closure of~\(Z_{g,\Rb}\).
  Let~\(L\) be a compact neighbourhood of~\(p_g(z)\).
  Then \(Z_{g,\Rb}\cap p_g^{-1}(L)\) is compact, hence closed in the
  Hausdorff space~\(Z_g\).
  Since \(p_g^{-1}(\mathrm{int}\,L)\) is an open neighbourhood
  of~\(z\), the point~\(z\) lies in the closure of
  \(Z_{g,\Rb}\cap p_g^{-1}(L)\), and so \(z\in Z_{g,\Rb}\).
  Thus \ref{lem:ZR_closed_closed} and \ref{lem:ZR_closed_pg} are
  equivalent.

  Assume~\ref{lem:ZR_closed_pg}.
  The preimage of~\(\Rel_g\) in~\(Z_{g,\Rb}\) is
  \(r_{g*}^{-1}(\Rel_g)\), and the restriction of a proper map to the
  preimage of an open subset is proper onto that subset.
  This gives~\ref{lem:ZR_closed_proper}.
  Conversely, assume~\ref{lem:ZR_closed_proper} and let
  \(u\in\Rel_g\).
  Choose an open neighbourhood~\(V\) of~\(u\) whose
  closure~\(\overline{V}\) is compact and contained in~\(\Rel_g\).
  Then \(K\defeq r_{g*}^{-1}(\overline{V})\) is compact by assumption.
  We have \(N(V,K)=\infty_V\subseteq\infty_{\Rel_g}\).
  Thus~\(\infty_{\Rel_g}\) is open, making~\(Z_{g,\Rb}\) closed
  in~\(Z_g\).
  This shows~\ref{lem:ZR_closed_closed}.
\end{proof}

\begin{definition}
  \label{def:covering}
  Let~\(\Rb\) be a covariance family and let~\(Y\) be an
  \(F\)\nb-action.
  Let \(\Sigma_\Rb(Y)\subseteq Y\) be the set of all \(v\in Y\) such
  that, if \(v\in Y_x\), then \(\rho_{Y,g}(v)\in Z_{g,\Rb}\) for all
  arrows~\(g\) with target~\(x\).
  We say that~\(Y\) \emph{covers~\(\Rb\)} if \(\Sigma_\Rb(Y)=Y\).
  Let \(\Act(F,\Rb)\subseteq\Act(F)\) be the full subcategory of
  \(F\)\nb-actions covering~\(\Rb\).
\end{definition}

\begin{lemma}
  \label{lem:covering}
  Let~\(\Rb\) be a covariance family.
  \begin{enumerate}[label=\textup{(\ref*{lem:covering}.\arabic*)},
    leftmargin=*,labelindent=0em]
  \item \label{lem:covering_condition}%
    An \(F\)\nb-action~\(Y\) covers~\(\Rb\) if and only if it
    satisfies the \emph{covering condition}
    \(r_Y^{-1}(\Rel_g)\subseteq\X_g\cdot Y_y\) for all arrows
    \(g\colon x\leftarrow y\).
  \item \label{lem:covering_pointwise}%
    \(\Sigma_\Rb\) is a pointwise condition.
  \item \label{lem:covering_closed}%
    If~\(F\) is relatively proper with respect to~\(\Rb\), then
    \(\Sigma_\Rb(Y)\) is closed in~\(Y\) for every
    \(F\)\nb-action~\(Y\).
  \end{enumerate}
\end{lemma}

\begin{proof}
  A point \(v\in Y_x\) satisfies \(\rho_{Y,g}(v)\in\infty_{\Rel_g}\) if
  and only if \(v\notin\X_g\cdot Y_y\) and \(r_Y(v)\in\Rel_g\).
  This gives~\ref{lem:covering_condition}.
  If \(f\colon Y\to Y'\) is a morphism, then \(f(Y_x)\subseteq Y'_x\)
  and \(\rho_{Y',g}\circ f=\rho_{Y,g}\) by
  Lemma~\ref{lem:naturality}.
  This implies \(f^{-1}(\Sigma_\Rb(Y'))=\Sigma_\Rb(Y)\).
  If~\(F\) is relatively proper, then each~\(Z_{g,\Rb}\) is closed
  in~\(Z_g\) by Lemma~\ref{lem:ZR_closed}.
  Since the maps~\(\rho_{Y,g}\) are continuous,
  \(\Sigma_\Rb(Y)\cap Y_x=\bigcap_g\rho_{Y,g}^{-1}(Z_{g,\Rb})\) is
  closed in~\(Y_x\), and~\(Y_x\) is clopen in~\(Y\).
\end{proof}

The covering condition for identity arrows is automatic because
\(\X_{1_x}\cdot Y_x=Y_x\).
In contrast to the closedness condition
(Corollary~\ref{cor:generators}), covering conditions cannot be
reduced to generating arrows because there is no compatibility
between the subsets~\(\Rel_g\).

The point of the following example is that the
subset~\(Y_{\Sigma_\Rb}\) may be much smaller than~\(\Sigma_\Rb(Y)\).

\begin{example}
  \label{exa:covering_not_invariant}
  Let \(\G\) be trivial, let \(\X\) be a single point and consider
  the diagram~\(F_\X\) of Section~\ref{sec:single}.
  Let \(\Rel_1\) be the single point of~\(\G^0\) and \(\Rel_n=\emptyset\)
  for \(n\neq1\).
  Let \(Y=\N\) with \(\xi\cdot k\defeq k+1\).
  This is an \(F_\X\)\nb-action because~\(Y\) is discrete.
  Here \(\X\cdot Y=\N\setminus\{0\}\), so
  \(\Sigma_\Rb(Y)=\N\setminus\{0\}\).
  This subset is not invariant because \(1=\xi\cdot 0\).
  The only invariant subsets of~\(Y\) are \(\emptyset\) and~\(Y\), so
  \(Y_{\Sigma_\Rb}=\emptyset\).
\end{example}

Let \(\Omega_\Rb\defeq\Omega_{\Sigma_\Rb}\) be the largest invariant
subset of~\(\Omega\) contained in \(\Sigma_\Rb(\Omega)\).

\begin{theorem}
  \label{the:covering_universal}
  Let~\(F\) be a diagram of locally compact groupoid correspondences
  and~\(\Rb\) a covariance family for~\(F\).
  \begin{enumerate}[label=\textup{(\ref*{the:covering_universal}.\arabic*)},
    leftmargin=*,labelindent=0em]
  \item \label{the:covering_universal_terminal}%
    The space~\(\Omega_\Rb\) with the restricted action is a universal
    action in \(\Act(F,\Rb)\), which we also call a \emph{universal
      action covering~\(\Rb\)}.
    It is Hausdorff, and the restriction \(\Omega_\Rb\rtimes\IS(F)\)
    of \(\Omega\rtimes\IS(F)\) to~\(\Omega_\Rb\) is a groupoid model
    for \(F\)\nb-actions covering~\(\Rb\).
  \item \label{the:covering_universal_closed}%
    If~\(F\) is relatively proper with respect to~\(\Rb\), then
    \(\Omega_\Rb\) is closed in~\(\Omega\).
    Hence it is locally compact Hausdorff, its anchor map
    \(\Omega_\Rb\to\G_F^0\) is proper, and the statements of
    Corollary~\textup{\ref{cor:universal_proper}} hold
    for~\(\Omega_\Rb\).
  \end{enumerate}
\end{theorem}

\begin{proof}
  By~\ref{lem:covering_pointwise}, we may apply
  Theorem~\ref{the:restricted_universal} to~\(\Sigma_\Rb\).
  This gives~\ref{the:covering_universal_terminal}.
  If~\(F\) is relatively proper, then \(\Sigma_\Rb(\Omega)\) is closed
  by~\ref{lem:covering_closed}.
  So~\ref{the:covering_universal_closed} follows from
  Theorem~\ref{the:restricted_universal}.
\end{proof}

\subsection{Comparison with earlier definitions}

An \(F\)\nb-pre-action satisfies the covering condition
for~\(\Rb_{\max}\) if and only if \(\X_g\cdot Y_y=Y_x\) for all
arrows~\(g\), and then it is automatically an \(F\)\nb-action.
So \(\Act(F,\Rb_{\max})\) is the category of actions
in~\cites{Meyer:Diagrams_models, Ko-Meyer:Groupoid_models}, and
\(\Omega_{\Rb_{\max}}\) is the universal action constructed
in~\cite{Ko-Meyer:Groupoid_models}.
Theorem~\ref{the:covering_universal} for~\(\Rb_{\max}\) recovers
\cite{Ko-Meyer:Groupoid_models}*{Theorems~5.7 and~6.3} for locally
compact diagrams.

For a single correspondence \(\X\colon\G\leftarrow\G\) and an open
invariant subset \(\Rel\subseteq\G^0\), let
\(\Rb_\Rel\defeq(\Rel_n)_{n\in\N}\) be the covariance family
for~\(F_\X\) with \(\Rel_1\defeq\Rel\) and \(\Rel_n\defeq\emptyset\)
for \(n\neq1\).

\begin{proposition}
  \label{pro:single_correspondence_relative}
  The isomorphism of categories in
  Proposition~\textup{\ref{pro:single_correspondence}} restricts to an
  isomorphism from \(\Act(F_\X,\Rb_\Rel)\) onto the category of
  actions of \((\G,\X,\Rel)\) in the sense
  of~\cite{Meyer:Groupoid_models_relative}*{Definition~3.1}.
\end{proposition}

\begin{proof}
  An action of \((\G,\X,\Rel)\) is an action of
  \((\G,\X,\emptyset)\) that satisfies, in addition, the covering
  condition over~\(\Rel\) for~\(\X\).
  This is the covering condition over~\(\Rel_1\) in
  Lemma~\ref{lem:covering}.
  The covering conditions over~\(\Rel_n\) for \(n\neq1\) are empty.
\end{proof}

Being relatively proper with respect to~\(\Rb_\Rel\) means that
\(r_*\colon\X/\G\to\G^0\) is proper over \(\Rel\subseteq\G^0\), which
is always assumed in~\cite{Meyer:Groupoid_models_relative}.

\section{Nica covariance}
\label{sec:Nica}

Let~\(F\) be a diagram of (locally compact) groupoid correspondences.
For an \(F\)\nb-pre-action~\(Y\) and an arrow
\(g\colon x\leftarrow y\), we abbreviate
\(D_g(Y)\defeq\X_g\cdot Y_y\subseteq Y_x\).
For an object~\(x\), let~\(\Cat^x\) be the set of arrows with
target~\(x\).
For \(g\in\Cat\), let
\[
  g\Cat\defeq\{ga : a\in\Cat,\ s(g)=r(a)\}.
\]

\subsection{Definition and universal actions}

\begin{definition}
  \label{def:Nica}
  Let~\(Y\) be an \(F\)\nb-pre-action and \(v\in Y_x\).
  Let
  \[
    \Delta_Y(v)\defeq
    \{g\in\Cat^x : v\in D_g(Y)\}
    = \{g\in\Cat^x : \rho_{Y,g}(v)\in \dX_g\}.
  \]
  We call~\(v\) a \emph{Nica-covariant point} if
  \(g\Cat\cap h\Cat\cap \Delta_Y(v)\neq\emptyset\) for all
  \(g,h\in \Delta_Y(v)\).
  Let \(\Sigma_{\mathrm{N}}(Y)\subseteq Y\) be the set of
  Nica-covariant points.
  We call~\(Y\) \emph{Nica covariant} if \(\Sigma_{\mathrm{N}}(Y)=Y\).
\end{definition}

\begin{lemma}
  \label{lem:Nica_union}
  Let~\(Y\) carry an \(F\)\nb-pre-action.
  If \(g\in\Cat^x\) and \(a\in\Cat\) satisfy \(s(g)=r(a)\), then
  \(D_{ga}(Y)\subseteq D_g(Y)\).
  Hence~\(Y\) is Nica covariant if and only if
  \begin{equation}
    \label{eq:Nica-covariance_union}
    D_g(Y)\cap D_h(Y) = \bigcup_{k\in g\Cat\cap h\Cat} D_k(Y)    
  \end{equation}
  for all \(g,h\in\Cat^x\) and all objects~\(x\); here an empty union
  is understood as~\(\emptyset\).
\end{lemma}

\begin{proof}
  By~\ref{lem:pre-action_compose},
  \(D_{g a}(Y)=\X_g\cdot D_a(Y)\subseteq\X_g\cdot Y_{s(g)}=D_g(Y)\).
  Hence the right-hand side in~\eqref{eq:Nica-covariance_union} is
  always contained in the left-hand side.
  The reverse inclusion at a point \(v\in D_g(Y)\cap D_h(Y)\) says
  exactly that \(g\Cat\cap h\Cat\cap \Delta_Y(v)\neq\emptyset\).
\end{proof}

Lemma~\ref{lem:Nica_union} also says that \(g\in h\Cat\) and
\(g\in\Delta_Y(v)\) implies \(h\in\Delta_Y(v)\).
In particular, \(\Delta_Y(v)\) for \(v\in Y_x\) always
contains~\(1_x\).
A point~\(v\) is Nica covariant if and only if the set \(\Delta_Y(v)\)
with the preorder defined by \(k\in g\Cat\) is directed.

\begin{example}
  \label{exa:Nica_N2}
  Let \(\Cat=(\N^d,+)\).
  Then \(g\Cat\cap h\Cat=(g\vee h)+\N^d\), where~\(\vee\) is the
  coordinatewise maximum.
  So Nica covariance means \(D_g(Y)\cap D_h(Y)=D_{g\vee h}(Y)\) for
  all \(g,h\in\N^d\).

  Let \(d=2\), let all \(\G\) and~\(\X_g\) be singletons and let
  \(Y=\N\) with \((m,n)\cdot k\defeq k+m+2n\).
  This is an \(F\)\nb-action because~\(Y\) is discrete.
  It is not Nica covariant, because
  \(2\in D_{(1,0)}(Y)\cap D_{(0,1)}(Y)\) but \(2\notin D_{(1,1)}(Y)\).
  More precisely, \(\Delta_Y(k)=\{(m,n): m+2n\le k\}\), and this is
  directed if and only if \(k\le 1\).
  So \(\Sigma_{\mathrm{N}}(Y)=\{0,1\}\), which is not invariant, and
  the largest invariant subset of~\(Y\) contained in it is empty.
  On \(\ell^2(\N)\), this action gives the commuting isometries
  \(V_1=S\) and \(V_2=S^2\), where~\(S\) is the unilateral shift.
  Since \(V_1^*\) and~\(V_2\) do not commute, the representation
  of~\(\N^2\) defined by \(V_1\) and~\(V_2\) is not Nica covariant in
  the sense of~\cite{Fowler:Product_systems}.
\end{example}

\begin{lemma}
  \label{lem:Nica_morphisms}
  Let \(f\colon Y\to Y'\) be a morphism of \(F\)\nb-pre-actions.
  Then \(\Delta_{Y'}(f(v))=\Delta_Y(v)\) for all \(v\in Y\).
  Hence \(f^{-1}(\Sigma_{\mathrm{N}}(Y'))=\Sigma_{\mathrm{N}}(Y)\),
  and~\(\Sigma_{\mathrm{N}}\) is a pointwise condition on
  \(F\)\nb-actions.
\end{lemma}

\begin{proof}
  The map~\(f\) maps~\(Y_x\) to~\(Y'_x\).
  The image condition \(f^{-1}(D_g(Y'))=D_g(Y)\) says that
  \(g\in \Delta_{Y'}(f(v))\) if and only if \(g\in \Delta_Y(v)\).
\end{proof}

For a covariance family~\(\Rb\), let \(\Act_{\mathrm{N}}(F,\Rb)\)
be the full subcategory of \(\Act(F,\Rb)\) consisting of
Nica-covariant \(F\)\nb-actions covering~\(\Rb\), and let
\(\Act_{\mathrm{N}}(F)\) be the full subcategory of \(\Act(F)\)
consisting of Nica-covariant \(F\)\nb-actions.
Let
\[
  \Omega_{\mathrm{N}}\defeq\Omega_{\Sigma_{\mathrm{N}}},\qquad
  \Omega_{\mathrm{N},\Rb}\defeq\Omega_{\Sigma_{\mathrm{N}}\cap\Sigma_\Rb}.
\]

\begin{theorem}
  \label{the:Nica_universal}
  The space \(\Omega_{\mathrm{N}}\) is the largest invariant subset
  of~\(\Omega\) on which the action is Nica covariant.
  With the restricted action, it is a universal Nica-covariant
  \(F\)\nb-action, and \(\Omega_{\mathrm{N}}\rtimes\IS(F)\) is a
  groupoid model for Nica-covariant \(F\)\nb-actions.
  Similarly, \(\Omega_{\mathrm{N},\Rb}\) is universal among
  Nica-covariant \(F\)\nb-actions covering~\(\Rb\), and
  \(\Omega_{\mathrm{N},\Rb}\rtimes\IS(F)\) is a groupoid model for
  these actions.
  Both \(\Omega_{\mathrm{N}}\) and \(\Omega_{\mathrm{N},\Rb}\) are
  Hausdorff.
\end{theorem}

\begin{proof}
  Apply Theorem~\ref{the:restricted_universal} to the pointwise
  conditions \(\Sigma_{\mathrm{N}}\) and
  \(\Sigma_{\mathrm{N}}\cap\Sigma_\Rb\)
  (see Lemmas \ref{lem:Nica_morphisms} and~\ref{lem:covering}).
\end{proof}

\begin{proposition}
  \label{pro:Nica_Ore}
  Assume that any two arrows of~\(\Cat\) with the same target have a
  common right multiple, that is, \(g\Cat\cap h\Cat\neq\emptyset\) for
  all \(x\in\Cat^0\) and all \(g,h\in\Cat^x\).
  Then every \(F\)\nb-pre-action with \(\X_g\cdot Y_y=Y_x\) for all
  arrows \(g\colon x\leftarrow y\) is Nica covariant.
  Hence \(\Act_{\mathrm{N}}(F,\Rb_{\max})=\Act(F,\Rb_{\max})\), and
  the universal action \(\Omega_{\Rb_{\max}}\)
  of~\cite{Ko-Meyer:Groupoid_models} and the groupoid model
  of~\cite{Meyer:Diagrams_models} are also universal for
  Nica-covariant actions with surjective action maps.
\end{proposition}

\begin{proof}
  If \(\X_g\cdot Y_y=Y_x\) for all~\(g\), then
  \(\Delta_Y(v)=\Cat^x\) for all \(v\in Y_x\).
  For \(g,h\in\Cat^x\), there is \(k\in g\Cat\cap h\Cat\) by
  assumption, and \(k\in\Cat^x=\Delta_Y(v)\).
  So~\(v\) is a Nica-covariant point.
  As explained in Section~\ref{sec:covering}, the \(F\)\nb-actions
  covering~\(\Rb_{\max}\) are exactly the pre-actions with surjective
  action maps.
  So the categories \(\Act_{\mathrm{N}}(F,\Rb_{\max})\) and
  \(\Act(F,\Rb_{\max})\) coincide and have the same terminal object.
\end{proof}

The assumption in Proposition~\ref{pro:Nica_Ore} cannot be dropped.
Let~\(\Cat\) be the free monoid on two generators \(a,b\) and let all
groupoids and correspondences be trivial.
The one-point space with both generators acting identically is an
action with surjective action maps.
It is not Nica covariant because \(a,b\in\Delta_Y(v)\) but
\(a\Cat\cap b\Cat=\emptyset\).
In fact, \(\Omega_{\mathrm{N},\Rb_{\max}}=\emptyset\) in this case,
whereas \(\Omega_{\Rb_{\max}}\neq\emptyset\).

\subsection{Right LCM shapes and truncation maps}

In order to formulate a sufficient condition for
\(\Omega_{\mathrm{N}} \subseteq \Omega\) to be closed, we now restrict
the shape category~\(\Cat\) of the diagram.

\begin{definition}
  \label{def:right_LCM}
  We call~\(\Cat\) \emph{left cancellative} if \(ga=ga'\) implies
  \(a=a'\).
  We call~\(\Cat\) \emph{right LCM} if, for all \(g,h\in\Cat^x\), the
  set \(g\Cat\cap h\Cat\) is either empty or of the form~\(k\Cat\) for
  some \(k\in\Cat^x\).
\end{definition}

For instance, the positive cone~\(P\) of a quasi-lattice ordered
group, viewed as a category with one object, is left cancellative and
right LCM.
In that case, \(g P\cap h P\) is \((g\vee h)P\) or~\(\emptyset\).

\begin{lemma}
  \label{lem:Nica_LCM}
  Let~\(\Cat\) be right LCM.
  An \(F\)\nb-pre-action~\(Y\) is Nica covariant if and only if, for all
  \(g,h\in\Cat^x\), the following hold:
  \begin{itemize}
  \item \(D_g(Y)\cap D_h(Y)=\emptyset\) if
    \(g\Cat\cap h\Cat=\emptyset\);
  \item \(D_g(Y)\cap D_h(Y)=D_k(Y)\) if \(g\Cat\cap h\Cat=k\Cat\).
  \end{itemize}
\end{lemma}

\begin{proof}
  If \(g\Cat\cap h\Cat=k\Cat\), then \(\bigcup_{a}D_{ka}(Y)=D_k(Y)\)
  because \(D_{ka}(Y)\subseteq D_k(Y)\) by Lemma~\ref{lem:Nica_union}
  and \(k=k1_{s(k)}\).
  Now apply Lemma~\ref{lem:Nica_union}.
\end{proof}

Let~\(\Cat\) be left cancellative, let \(g\colon x\leftarrow y\), and
let \(k\in g\Cat\).
Then \(k=ga\) for a unique arrow \(a\colon y\leftarrow z\).

\begin{lemma}
  \label{lem:truncation}
  There is a unique continuous map \(\pi_{k,g}\colon \dX_k\to \dX_g\)
  with \(\pi_{k,g}(\pi_k(\xi\eta))=\pi_g(\xi)\) for all composable
  \(\xi\in\X_g\), \(\eta\in\X_a\).
  It satisfies \(r_{g*}\circ\pi_{k,g}=r_{k*}\).
  For every \(F\)\nb-pre-action~\(Y\), we have
  \[
    \rho_{Y,g}(v)=\pi_{k,g}(\rho_{Y,k}(v))\qquad\text{for all } v\in D_k(Y).
  \]
\end{lemma}

\begin{proof}
  The map \(\X_g\times_{s,\G_y^0,r}\X_a\to \dX_g\),
  \((\xi,\eta)\mapsto\pi_g(\xi)\), is continuous and invariant under
  \((\xi,\eta)\mapsto(\xi\gamma,\gamma^{-1}\eta)\).
  So it descends to a continuous map on \(\X_g\circ_{\G_y}\X_a\),
  which is identified with~\(\X_k\) by~\(\mu_{g,a}\).
  This map is invariant under the right \(\G_z\)\nb-action
  \(\xi\eta\mapsto\xi(\eta\delta)\), so it descends further to a map
  \(\pi_{k,g}\colon \dX_k \to \dX_g\).
  Since the relevant maps are quotient maps, \(\pi_{k,g}\) is
  continuous and unique.

  The identity \(r_{g*}\circ\pi_{k,g}=r_{k*}\) holds because
  \(r(\xi\eta)=r(\xi)\).
  If \(v\in D_k(Y)\), write \(v=(\xi\eta)\cdot w\).
  Then \(v=\xi\cdot(\eta\cdot w)\), so
  \(\rho_{Y,g}(v)=\pi_g(\xi)=\pi_{k,g}(\pi_k(\xi\eta))=\pi_{k,g}(\rho_{Y,k}(v))\).
\end{proof}

\begin{definition}
  \label{def:compactly_aligned}
  Let~\(\Cat\) be left cancellative and right LCM.
  We call~\(F\) \emph{compactly aligned} if, for all \(g,h\in\Cat^x\)
  and all~\(k\) with \(g\Cat\cap h\Cat=k\Cat\), the continuous map
  \[
    \tau_{g,h}^k\defeq(\pi_{k,g},\pi_{k,h})\colon
    \dX_k\to \dX_g\times \dX_h
  \]
  is proper.
\end{definition}

\begin{lemma}
  \label{lem:compactly_aligned_examples}
  Let~\(\Cat\) be left cancellative and right LCM, and let \(k=ga\).
  \begin{enumerate}[label=\textup{(\ref*{lem:compactly_aligned_examples}.\arabic*)},
    leftmargin=*,labelindent=0em]
  \item \label{lem:compactly_aligned_truncation}%
    If \(\X_a\) is proper, then \(\pi_{k,g}\) is proper.
  \item \label{lem:compactly_aligned_tau}%
    If \(\pi_{k,g}\) is proper, then \(\tau^k_{g,h}\) is proper for
    all \(h\in\Cat^x\) with \(g\Cat \cap h\Cat = k\Cat\).
  \end{enumerate}
  In particular, \(F\) is compactly aligned in each of the following
  cases:
  \begin{itemize}
  \item all correspondences~\(\X_g\) are proper;
  \item for all \(g,h\in\Cat^x\), one of \(g\Cat\subseteq h\Cat\) or
    \(h\Cat\subseteq g\Cat\) holds.
  \end{itemize}
  The second case covers~\(\N\) and other monoids whose principal
  right ideals are totally ordered by inclusion.
\end{lemma}

\begin{proof}
  We first prove~\ref{lem:compactly_aligned_truncation}.
  Let \(K\subseteq \dX_g\) be compact.
  Cover~\(K\) by finitely many sets~\(\pi_g(L_j)\), where each \(L_j\)
  is a compact subset of a slice of~\(\X_g\).
  This is possible because slices form a basis, \(\pi_g\) is open, and
  slices are locally compact.
  Let
  \[
    C_j\defeq\{(\xi,e)\in L_j\times \dX_a : s(\xi)=r_{a*}(e)\}.
  \]
  This is closed in the set \(L_j\times r_{a*}^{-1}(s(L_j))\),
  which is compact because~\(\X_a\) is proper.
  The map \(C_j\to \dX_k\),
  \((\xi,\pi_a(\eta))\mapsto\pi_k(\xi\eta)\), is well defined and
  continuous; continuity uses that the map
  \(L_j \times_{\G_y^0} \X_a \to L_j \times_{\G_y^0} \dX_a\) is a
  local homeomorphism as a pullback of the local homeomorphism
  \(\pi_a\colon \X_a\to \dX_a\).
  So the image~\(M_j\) of~\(C_j\) in~\(\dX_k\) is compact, and
  \(\pi_{k,g}^{-1}(\pi_g(L_j))\subseteq M_j\), because every element
  of \(\dX_k\) is of the form \(\pi_k(\xi\eta)\) and
  \(\pi_g(\xi)\in\pi_g(L_j)\) allows us to replace~\(\xi\) by an
  element of~\(L_j\).
  Since~\(\dX_g\) is Hausdorff, \(\pi_{k,g}^{-1}(K)\) is a closed
  subset of \(\bigcup_j M_j\) and thus compact.

  Next we prove~\ref{lem:compactly_aligned_tau}.
  If \(N\subseteq \dX_g\times \dX_h\) is compact, then
  \((\tau^k_{g,h})^{-1}(N)\) is closed and contained in the compact
  set \(\pi_{k,g}^{-1}(\mathrm{pr}_1(N))\).

  If~\(F\) is proper, then \ref{lem:compactly_aligned_truncation}
  and~\ref{lem:compactly_aligned_tau} apply directly.
  If \(g\Cat\subseteq h\Cat\), then we may take \(k=g\), and
  \ref{lem:compactly_aligned_tau} shows that~\(\tau^g_{g,h}\) is
  proper because \(\pi_{g,g}=\mathrm{id}\) is proper.
  If \(g\Cat = k\Cat\), then \(g = k a\) and \(k = g b\) for some
  arrows \(a,b\in\Cat\).
  Then \(g = g b a\) and \(k = k a b\) implies that \(b a\)
  and~\(a b\) are inverse to each other because~\(\Cat\) is left
  cancellative.
  Thus the generator of~\(g\Cat\) is unique up to multiplication by an
  invertible element.
  Since the correspondence~\(\X_u\) is an equivalence for invertible
  \(u\colon y \leftarrow z\), it follows that \(\pi_{k,g}\) is a
  homeomorphism.
  So~\(\tau^k_{g,h}\) remains proper for any other~\(k\) with
  \(g\Cat = k\Cat\).
  The case  \(h\Cat\subseteq g\Cat\) is treated by symmetry.
\end{proof}

\begin{remark}
  \label{rem:Nica_motivation}
  We briefly explain where the names ``compact alignment'' and ``Nica
  covariance'' come from.
  This is not used in this article, and we only sketch the arguments.
  We assume~\(\Cat\) to be a monoid.
  Then the \(\Cst\)\nb-correspondences \(\Cst(\X_g)\) form a product
  system in the sense of~\cite{Fowler:Product_systems}.
  We also assume~\(\Cat\) to be left cancellative and right LCM; the
  most important example is the positive cone of a quasi-lattice
  ordered group.
  Let \(g\colon x\leftarrow y\).
  For \(f\in\Cont_0(\dX_g)\), pointwise multiplication by
  \(f\circ\pi_g\) is a compact operator on \(\Cst(\X_g)\).
  This identifies \(\Cont_0(\dX_g)\) with a \(\Cst\)\nb-subalgebra
  of~\(\mathbb{K}(\Cst(\X_g))\).
  If \(k=ga\), then
  \(\Cst(\X_k)\cong\Cst(\X_g)\otimes_{\Cst(\G_y)}\Cst(\X_a)\), and the
  operator \(f\otimes1\) on \(\Cst(\X_k)\) is pointwise multiplication
  by \(f\circ\pi_{k,g}\circ\pi_k\).
  Now let \(g,h\in\Cat^x\) with \(g\Cat\cap h\Cat=k\Cat\), and let
  \(f_1\in\Cont_0(\dX_g)\) and \(f_2\in\Cont_0(\dX_h)\).
  Then \((f_1\otimes1)(f_2\otimes1)\) is multiplication by the
  function \((f_1 \circ \pi_{k,g}) \cdot (f_2\circ\pi_{k,h})\)
  on~\(\dX_k\).
  This bounded function belongs to \(\Cont_0(\dX_k)\) for all
  \(f_1,f_2\) if and only if \(\tau^k_{g,h}\) is proper.
  The proof of
  \cite{Antunes-Ko-Meyer:Groupoid_correspondences}*{Theorem~7.14}
  shows that the inclusions
  \(\Cont_0(\dX_k) \to \mathbb{K}(\Cst(\X_k))\) are nondegenerate.
  As a consequence, the multiplication by a function in
  \(\Cont_\mathrm{b}(\dX_k)\) is only compact on \(\Cst(\X_k)\) if
  that function belongs to \(\Cont_0(\dX_k)\).
  So our diagram~\(F\) must be compactly aligned if the associated
  product system is compactly aligned in Fowler's sense.
  Conversely, since the inclusions
  \(\Cont_0(\dX_k) \to \mathbb{K}(\Cst(\X_k))\) are nondegenerate, the
  Cohen--Hewitt Factorisation Theorem allows us to write any compact
  operators on \(\Cst(\X_g)\) and~\(\Cst(\X_h)\) as \(T_1 f_1\)
  and~\(f_2 T_2\), respectively, with
  \(T_1\in \mathbb{K}(\Cst(\X_g))\), \(f_1\in \Cont_0(\dX_g)\),
  \(f_2\in \Cont_0(\dX_h)\), and \(T_2\in \mathbb{K}(\Cst(\X_h))\).
  If \((f_1\otimes1)(f_2\otimes1)\) is compact on \(\Cst(\X_k)\), then
  so is \((T_1 f_1\otimes 1) (f_2 T_2\otimes 1)\).
  So the product system is compactly aligned in the sense of
  \cite{Fowler:Product_systems}*{Definition~5.7} if and only if the
  diagram of groupoid correspondences is compactly aligned.

  Assume now that~\(F\) is compactly aligned, and let~\(Y\) be a
  locally compact Hausdorff \(F\)\nb-action.
  For \(f\in\Cont_0(\dX_g)\), let \(\tilde f\in\Cont_0(Z_g)\) be its
  extension by zero on~\(\infty_{\G_x^0}\).
  There is a canonical representation of the correspondences
  \(\Cst(\X_g)\) by multipliers of \(\Cst(Y\rtimes\IS(F))\).
  This induces \(^*\)\nb-homomorphisms~\(\psi^{(g)}\) on
  \(\mathbb{K}(\Cst(\X_g))\).
  Here \(\psi^{(g)}(f)\) is multiplication by the function
  \(\tilde f\circ\rho_{Y,g}\) on~\(Y_x\), extended by zero to~\(Y\).
  This function is continuous by the closedness condition.
  For \(f_1\) and~\(f_2\) as above, Fowler's Nica-covariance
  relation~\cite{Fowler:Product_systems}*{Definition~5.7} reads
  \[
    \psi^{(g)}(f_1)\,\psi^{(h)}(f_2)
    = \psi^{(k)}\bigl((f_1\otimes1)(f_2\otimes1)\bigr),
  \]
  where the right-hand side is replaced by~\(0\) if
  \(g\Cat\cap h\Cat=\emptyset\).
  The left-hand side is multiplication by
  \((\tilde f_1\circ\rho_{Y,g})\cdot(\tilde f_2\circ\rho_{Y,h})\).
  This function vanishes outside \(D_g(Y)\cap D_h(Y)\).
  By Lemma~\ref{lem:truncation}, the right-hand side is multiplication
  by the same function on~\(D_k(Y)\), and it vanishes outside
  \(D_k(Y)\).
  Since \(D_k(Y)\subseteq D_g(Y)\cap D_h(Y)\), the relation holds for
  all \(f_1\) and~\(f_2\) if and only if
  \(D_g(Y)\cap D_h(Y)=D_k(Y)\), where \(D_k(Y)\defeq\emptyset\) if
  \(g\Cat\cap h\Cat=\emptyset\).
  By Lemma~\ref{lem:Nica_LCM}, this holds for all \(g,h\in\Cat^x\)
  and all objects~\(x\) if and only if~\(Y\) is Nica covariant.
\end{remark}

\subsection{When Nica-covariant points are closed}

\begin{proposition}
  \label{pro:Nica_closed}
  Let~\(\Cat\) be left cancellative and right LCM and let~\(F\) be
  compactly aligned.
  Then \(\Sigma_{\mathrm{N}}(Y)\) is closed in~\(Y\) for every
  \(F\)\nb-action~\(Y\).
\end{proposition}

\begin{proof}
  Let \(v\in Y_x\) be in the closure of \(\Sigma_{\mathrm{N}}(Y)\) and
  let \(g,h\in\Delta_Y(v)\).
  We must find an element of \(g\Cat\cap h\Cat\cap\Delta_Y(v)\).
  Choose compact neighbourhoods \(K\subseteq \dX_g\) of
  \(\rho_{Y,g}(v)\) and \(L\subseteq \dX_h\) of \(\rho_{Y,h}(v)\).
  Since \(\rho_{Y,g}\) and~\(\rho_{Y,h}\) are continuous,
  \[
    W\defeq\rho_{Y,g}^{-1}(\mathrm{int}\,K)\cap
    \rho_{Y,h}^{-1}(\mathrm{int}\,L)
  \]
  is an open neighbourhood of~\(v\) in~\(Y_x\), and
  \(W\subseteq D_g(Y)\cap D_h(Y)\).
  So there is a net~\((w_i)\) in \(W\cap\Sigma_{\mathrm{N}}(Y)\)
  converging to~\(v\).

  Since \(g,h\in\Delta_Y(w_i)\) and~\(w_i\) is a Nica-covariant point,
  \(g\Cat\cap h\Cat\cap\Delta_Y(w_i)\neq\emptyset\).
  In particular, \(g\Cat\cap h\Cat\neq\emptyset\), so
  \(g\Cat\cap h\Cat=k\Cat\) for some~\(k\) because~\(\Cat\) is right
  LCM.
  Then \(\Delta_Y(w_i)\) contains an element of the form~\(ka\), and
  Lemma~\ref{lem:Nica_union} implies \(k\in\Delta_Y(w_i)\), that is,
  \(w_i\in D_k(Y)\).
  Lemma~\ref{lem:truncation} gives
  \(\tau^k_{g,h}(\rho_{Y,k}(w_i))=(\rho_{Y,g}(w_i),\rho_{Y,h}(w_i))\in
  K\times L\).
  Thus \(\rho_{Y,k}(w_i)\in M\defeq(\tau^k_{g,h})^{-1}(K\times L)\)
  for all~\(i\).
  The set~\(M\) is a compact subset of~\(\dX_k\) by compact alignment.
  Hence the image of~\(M\) in the Hausdorff space~\(Z_k\) is closed.
  Since \(\rho_{Y,k}\) is continuous,
  \(\rho_{Y,k}(v)=\lim\rho_{Y,k}(w_i)\in M\subseteq\dX_k\).
  So \(v\in D_k(Y)\), that is,
  \(k\in g\Cat\cap h\Cat\cap\Delta_Y(v)\).
\end{proof}

\begin{theorem}
  \label{the:Nica_universal_proper}
  Let~\(\Cat\) be left cancellative and right LCM and let~\(F\) be
  compactly aligned.
  Then \(\Omega_{\mathrm{N}}\) is closed in~\(\Omega\).
  Hence the universal Nica-covariant \(F\)\nb-action is locally
  compact Hausdorff, its anchor map \(\Omega_{\mathrm{N}}\to\G_F^0\)
  is proper, and the statements of
  Corollary~\textup{\ref{cor:universal_proper}} hold
  for~\(\Omega_{\mathrm{N}}\).
  If, in addition, \(F\) is relatively proper with respect to a
  covariance family~\(\Rb\), then the same statements hold for
  \(\Omega_{\mathrm{N},\Rb}\) and for Nica-covariant \(F\)\nb-actions
  covering~\(\Rb\).
\end{theorem}

\begin{proof}
  By Proposition~\ref{pro:Nica_closed},
  \(\Sigma_{\mathrm{N}}(\Omega)\) is closed.
  If~\(F\) is relatively proper with respect to~\(\Rb\), then the same
  holds for \(\Sigma_{\mathrm{N}}\cap\Sigma_\Rb\) by
  Lemma~\ref{lem:covering}.
  Now the claims follow from Theorem~\ref{the:restricted_universal}.
\end{proof}

\begin{remark}
  \label{rem:Nica_open}
  We do not know whether compact alignment is needed in
  Proposition~\ref{pro:Nica_closed}.
  Without it, the universal Nica-covariant action
  \(\Omega_{\mathrm{N}}\) still exists and is Hausdorff by
  Theorem~\ref{the:Nica_universal}, but we do not know whether it is
  locally compact.
\end{remark}


\bib{Albandik:Thesis}{thesis}{
  author={Albandik, Suliman},
  title={A colimit construction for groupoids},
  institution={Georg-August-Universit\"at G\"ottingen},
  date={2015},
  type={phdthesis},
  doi={10.53846/goediss-5785},
}

\bib{Albandik-Meyer:Product}{article}{
  author={Albandik, Suliman},
  author={Meyer, Ralf},
  title={Product systems over Ore monoids},
  journal={Doc. Math.},
  volume={20},
  date={2015},
  pages={1331--1402},
  issn={1431-0635},
  review={\MR {3452185}},
  doi={10.4171/DM/521},
}

\bib{Albandik-Meyer:Colimits}{article}{
  author={Albandik, Suliman},
  author={Meyer, Ralf},
  title={Colimits in the correspondence bicategory},
  journal={M\"unster J. Math.},
  volume={9},
  date={2016},
  pages={51--76},
  issn={1867-5778},
  doi={10.17879/45209432019},
  review={\MR {3549542}},
}

\bib{Antunes:Thesis}{thesis}{
  author={Antunes, Celso},
  title={C*-algebras of relatively proper groupoid correspondences},
  institution={Georg-August-Universit\"at G\"ottingen},
  type={phdthesis},
  date={2024},
  doi={10.53846/goediss-10930},
}

\bib{Antunes-Ko-Meyer:Groupoid_correspondences}{article}{
  author={Antunes, Celso},
  author={Ko, Joanna},
  author={Meyer, Ralf},
  title={The bicategory of groupoid correspondences},
  journal={New York J. Math.},
  date={2022},
  pages={1329--1364},
  volume={28},
  eprint={https://nyjm.albany.edu/j/2022/28-56.html},
  issn={1076-9803},
  review={\MR {4489452}},
}

\bib{Castro-Meyer:Graph_actors}{article}{
  author={de Castro, Gilles G.},
  author={Meyer, Ralf},
  issn={0024-6093},
  issn={1469-2120},
  doi={10.1112/blms.70339},
  review={\ZBmath {08197115}},
  title={Graph morphisms as groupoid actors},
  journal={Bull. Lond. Math. Soc.},
  volume={58},
  number={4},
  pages={Paper No. e70339, 17 pp.},
  date={2026},
  publisher={John Wiley \& Sons, Chichester; London Mathematical Society, London},
}

\bib{Exel:Inverse_combinatorial}{article}{
  author={Exel, Ruy},
  title={Inverse semigroups and combinatorial $C^*$\nobreakdash -algebras},
  journal={Bull. Braz. Math. Soc. (N.S.)},
  volume={39},
  date={2008},
  number={2},
  pages={191--313},
  issn={1678-7544},
  review={\MR {2419901}},
  doi={10.1007/s00574-008-0080-7},
}

\bib{Fowler:Product_systems}{article}{
  author={Fowler, Neal J.},
  title={Discrete product systems of Hilbert bimodules},
  journal={Pacific J. Math.},
  volume={204},
  date={2002},
  number={2},
  pages={335--375},
  issn={0030-8730},
  review={\MR {1907896}},
  doi={10.2140/pjm.2002.204.335},
}

\bib{Katsura:class_I}{article}{
  author={Katsura, Takeshi},
  title={A class of $C^*$\nobreakdash -algebras generalizing both graph algebras and homeomorphism $C^*$\nobreakdash -algebras. I. Fundamental results},
  journal={Trans. Amer. Math. Soc.},
  volume={356},
  date={2004},
  number={11},
  pages={4287--4322},
  issn={0002-9947},
  review={\MR {2067120}},
  doi={10.1090/S0002-9947-04-03636-0},
}

\bib{Ko-Meyer:Groupoid_models}{article}{
  author={Ko, Joanna},
  author={Meyer, Ralf},
  title={Existence of groupoid models for diagrams of groupoid correspondences},
  journal={Theory Appl. Categ.},
  volume={41},
  date={2024},
  pages={449--469},
  issn={1201-561X},
  eprint={http://www.tac.mta.ca/tac/volumes/41/13/41-13abs.html},
}

\bib{Meyer:Diagrams_models}{article}{
  author={Meyer, Ralf},
  title={Groupoid models for diagrams of groupoid correspondences},
  note={\arxiv {2203.12068}},
  status={eprint},
  date={2022},
}

\bib{Meyer:Groupoid_models_relative}{article}{
  author={Meyer, Ralf},
  title={Groupoid models for relative Cuntz--Pimsner algebras of groupoid correspondences},
  journal={Orbita Math.},
  volume={3},
  number={2},
  pages={145--184},
  date={2026},
  doi={10.2140/om.2026.3.145},
}

\bib{Meyer-Sehnem:Bicategorical_Pimsner}{article}{
  author={Meyer, Ralf},
  author={Sehnem, Camila Fabre},
  title={A bicategorical interpretation for relative Cuntz--Pimsner algebras},
  journal={Math. Scand.},
  volume={125},
  date={2019},
  number={1},
  pages={84--112},
  issn={0025-5521},
  review={\MR {4009326}},
  doi={10.7146/math.scand.a-112630},
}



\begin{bibdiv}
  \begin{biblist}
    \bibselect{references}
  \end{biblist}
\end{bibdiv}
\end{document}